\documentclass[10pt,a4paper]{article}

\usepackage[T1]{fontenc}
\usepackage[utf8]{inputenc}
\usepackage{lmodern}
\usepackage{amsmath}
\usepackage{amssymb}

\usepackage{tikz}
\usepackage{xcolor}
\usepackage{cite}
\usepackage{enumerate}
\usepackage{float}
\usetikzlibrary{arrows.meta,patterns,positioning,backgrounds,calc}
\usepackage[top=25mm,bottom=20mm,left=20mm,right=20mm]{geometry}
\usepackage{fancyhdr}
\usepackage{lastpage}
\usepackage{amsthm}
\usepackage{needspace}
\usepackage[framemethod=tikz]{mdframed}
\usepackage[bookmarks=true,bookmarksnumbered=true,unicode]{hyperref}

\newcommand{\TotalPageRef}{%
  \ifcsname r@LastPage\endcsname
    \pageref{LastPage}%
  \else
    ??%
  \fi
}
\everymath{\displaystyle}

\theoremstyle{plain}
\newtheorem{theorem}{Theorem}[section]
\newtheorem{lemma}[theorem]{Lemma}
\newtheorem{proposition}[theorem]{Proposition}
\newtheorem{corollary}[theorem]{Corollary}
\newtheorem{conjecture}[theorem]{Conjecture}
\theoremstyle{definition}
\newtheorem{definition}[theorem]{Definition}

\newlength{\ProofLastDepth}
\renewenvironment{proof}[1][\proofname]{%
  \par\Needspace{3\baselineskip}\pushQED{\qed}%
  \normalfont\noindent\textbf{#1.}\par\nobreak
  \mdfsetup{skipbelow=0pt}
  \begin{mdframed}[
    skipabove={\dimexpr\baselineskip-\ht\strutbox\relax},
    splittopskip=\topskip,
    splitbottomskip=0pt,
    leftmargin=12pt,
    innerleftmargin=8pt,
    innerrightmargin=0pt,
    innertopmargin=0pt,
    innerbottommargin=0pt,
    linecolor=black!30,
    linewidth=0.3pt,
    leftline=true,
    rightline=false,
    topline=false,
    bottomline=false,
    tikzsetting={dash pattern=on 2pt off 2pt}
  ]%
  \setlength{\parindent}{0pt}%
  \AddToHookNext{para/begin}{\strut}%
}{%
  \popQED\par\unskip\global\ProofLastDepth=\prevdepth
  \end{mdframed}\par\prevdepth=\ProofLastDepth
}

\tikzset{
  binary/size/.initial=22pt,
  binary/node/.style={circle,draw=black,line width=0.8pt,
    minimum size=\pgfkeysvalueof{/tikz/binary/size},inner sep=0pt,
    text height=1.6ex,text depth=0.4ex},
  binary/normal/.style={},
  binary/special/.style={path picture={
    \node[circle,draw=black,line width=0.8pt,
      minimum size={\pgfkeysvalueof{/tikz/binary/size}-4.6pt},inner sep=0pt]
      at (path picture bounding box.center) {};
  }},
  binary/black/.style={preaction={fill=white},
    pattern=north east lines,pattern color=black!45},
  binary/white/.style={fill=white},
  binary/label/.style={font=\footnotesize,fill=white,inner sep=0.5pt,
    text height=1.2ex,text depth=0.25ex},
  binary/branch/.style={semithick,draw=black},
  binary/edge/.style={binary/branch,-{Latex[length=1.6mm,width=1.15mm]}},
  binary/bit/.style={font=\small,fill=white,inner sep=1pt}
}
\newcommand{\AssignmentNode}[6][]{%
  \node[binary/node,#1] (#2) at (#3) {$#4$};
  \node[binary/label,above=0.5pt of #2] (#2-name) {$#5$};
  \node[binary/label,below=0.5pt of #2] (#2-counter) {$#6$};
}

\hypersetup{
  pdftitle={
    Strong Completeness of Causal and Chronological Future Modal Logics in Minkowski Spacetime
  },
  pdfauthor={Shu Suzuki}
}

\allowdisplaybreaks

\title{Strong Completeness of Causal and Chronological Future Modal Logics in Minkowski Spacetime}
\author{Shu Suzuki\\ \small \href{mailto:suzuki.s.d29d@m.isct.ac.jp}{\nolinkurl{suzuki.s.d29d@m.isct.ac.jp}} / \href{mailto:fity.gset@gmail.com}{\nolinkurl{fity.gset@gmail.com}}\\ \small Department of Mathematical and Computing Science, Institute of Science Tokyo, Tokyo, Japan}
\date{December 28, 2026}

\begin{document}

\maketitle
\thispagestyle{empty}
\begin{abstract}
We extend the weak completeness results of Goldblatt (1980) and Shapirovsky--Shehtman (2003) to strong completeness of $S4.2$ and $OI.2$ with respect to $(\mathbb{R}^n,\le)$ and $(\mathbb{R}^n,<)$, respectively, for all $n\geq2$.
Here, $\le$ and $<$ are the reflexive causal and irreflexive chronological future relations in $n$-dimensional Minkowski spacetime.

Can reasoning about an event's possible futures distinguish spacetime dimensions given infinitely many premises?
With countably infinitely many propositional variables, the answer is ``No'': each relation brings the same local consequences in every dimension $n\geq2$.
The proofs of both theorems use the branching structure of a two-dimensional future cone to pull truth back from a countable model to spacetime.
\end{abstract}

\section{Introduction}

In special relativity, the speed of light in vacuum is the same in every inertial frame, and space and time are treated as an integrated whole.
Temporal logic has often been formulated over an order of times considered independently of spatial position.
From a naturalistic perspective in the philosophy of logic, the achievements of modern natural science can motivate an investigation of modal semantics based on an integrated spacetime.
From a non-naturalistic perspective, this investigation can also help clarify the relations between time, causal accessibility, and modality, without assuming that logical theory should be grounded in natural science.
In either case, we can investigate to what degree the temporal and causal structures described by physical theories can be expressed in modal languages, and examine whether spacetimes of different dimensions can be distinguished solely through causal modality.

A pioneering work in this field is that of Goldblatt [\citen{goldblatt1980}], who showed that, in $n$-dimensional Minkowski spacetime $\mathbb{R}^n$ $(n\geq 2)$ (the setting of special relativity), the set of valid formulae in the frame with the reflexive causal future relation $\leq$ is equal to the monomodal logic $S4.2$ (soundness and weak completeness).
More than twenty years later, Shapirovsky--Shehtman [\citen{shapirovskyShehtman2003}] proved that the set of valid formulae in the frame with the chronological future relation $<$ (allowing only strictly timelike accessibility) is equal to the monomodal logic $OI.2:= D4.2+ad_2$ (soundness and weak completeness) in the same spacetime.
Moreover, bimodal temporal logics with both future and past modalities have also been studied: validity is decidable in two dimensions [\citen{hirschReynolds2018}] and EXPTIME-hard in higher dimensions [\citen{hirschMcLean2022}].
For slower-than-light relations, validity is PSPACE-complete in two dimensions [\citen{hirschMcLean2018}].

However, those results for $S4.2$ and $OI.2$ do not establish strong completeness, i.e. local semantic consequence $\Gamma\models\varphi$ from arbitrary (possibly infinite) sets of premises on each Minkowski frame.
Their proofs rely on the finite model property and finite target frames.

Except in Subsection~5.3, we work with a countably infinite set of propositional variables.
For every $n\geq2$, we prove the following two main results.
\begin{enumerate}
  \item $S4.2$ is strongly complete with respect to $(\mathbb{R}^n,\leq)$ (in Theorem~\ref{thm:le-strong-completeness}).
  \item $OI.2$ is strongly complete with respect to $(\mathbb{R}^n,<)$ (in Theorem~\ref{thm:lt-strong-completeness}).
\end{enumerate}
Thus, for both relations, dimension-independence extends from validity to local consequence from arbitrary premises.
We also show that the countability assumption is essential by giving a counterexample to strong completeness for uncountably many propositional variables in Proposition~\ref{prop:uncountable}.

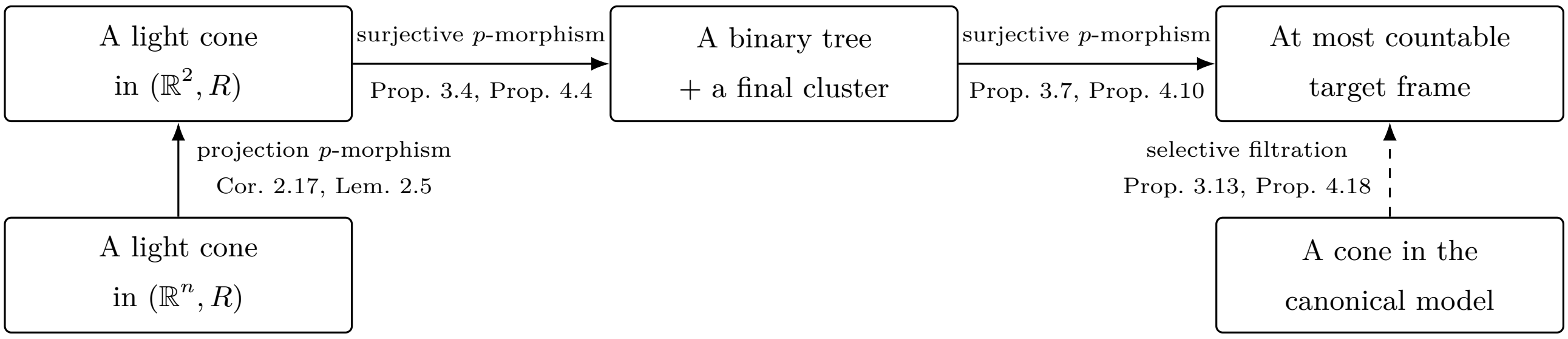
\begin{figure}[htbp]
  \centering
  \begin{tikzpicture}[
    >=Latex,
    block/.style={
      rectangle, draw=black, semithick, rounded corners=2pt,
      text width=3.5cm, minimum height=1.25cm, align=center,
      font=\small, inner sep=4pt
    },
    pmor/.style={->, semithick},
     filt/.style={->, semithick, dashed},
    lbl/.style={font=\scriptsize, align=center}
  ]
    \node[block] (cone) at (0, 0) {A light cone\\in $(\mathbb{R}^2,R)$};
    \node[block] (tree) at (6.6, 0) {A binary tree\\$+$ a final cluster};
    \node[block] (target) at (13.2, 0) {At most countable\\target frame};

    \node[block] (nd) at (0, -2.3) {A light cone\\in $(\mathbb{R}^n,R)$};
    \node[block] (canon) at (13.2, -2.3) {A cone in the\\canonical model};

    \draw[pmor] (cone) --
      node[lbl, above=2pt] {surjective $p$-morphism}
      node[lbl, below=2pt] {Prop.~\ref{prop:le-cone-map}, Prop.~\ref{prop:lt-cone-map}} (tree);
    \draw[pmor] (tree) --
      node[lbl, above=2pt] {surjective $p$-morphism}
      node[lbl, below=2pt] {Prop.~\ref{prop:terminal-extension}, Prop.~\ref{prop:lt-terminal-extension}} (target);
    \draw[pmor] (nd) -- node[lbl, right=2pt] {projection $p$-morphism\\
      Cor.~\ref{cor:Fn_to_F2_p-mor}, Lem.~\ref{lem:generated-truth}} (cone);
    
    \draw[filt] (canon) -- node[lbl, left=2pt] {selective filtration\\
      Prop.~\ref{prop:le-countable-model}, Prop.~\ref{prop:lt-countable-model}} (target);
  \end{tikzpicture}
  \caption{Overview of the unified strategy to prove strong completeness for $(\mathbb{R}^n,R)$ where $n\geq2$ and $R\in\{\leq,<\}$.}
  \label{fig:proof_overview}
\end{figure}

Our proof strategy for both main theorems is outlined in Figure~\ref{fig:proof_overview}.
Starting with a model in which the premises hold at one point, we obtain a suitable at most countable model.
Then, the maps in the figure allow us to pull its valuation back to spacetime, where all the premises hold together at an event.
We also prove that $S4.2$ is strongly complete with respect to $(\mathbb{R}^n,\beta)$ in every dimension $n\geq2$, for the reflexive closure $\beta$ of $<$ (in Corollary~\ref{cor:beta-strong-completeness}).
In addition, for the irreflexive causal relation $\alpha$, Subsection 5.2 states without proof some partial results on the axiomatization problem posed by Goldblatt [\citen{goldblatt1980}, Problem~1].
In particular, the logic of $\alpha$ in two dimensions is obtained by adding the axiom $.2$ to the logic of proper subintervals of the real line.

The rest of this paper is organized as follows.
In Section 2, we introduce the necessary preliminaries.
In Sections 3 and 4, we prove the strong completeness results for $S4.2$ and $OI.2$, respectively.
In Section 5, we discuss further results on $\alpha$ and $\beta$, together with the necessity of the countability assumption for propositional variables.
In Section 6, we introduce open questions and conjectures.

\section{Preliminaries}
In this paper, we study normal monomodal logics containing $K4$.

\subsection{Syntax}
Unless otherwise stated, let $\mathsf{Prop}$ be a countably infinite set of propositional variables.
The set $\mathsf{Form}$ of formulae is generated by the following BNF:
$$\mathsf{Form}\ni\varphi=p\mid\bot\mid\varphi\rightarrow\varphi\mid\Diamond\varphi$$ where $p\in\mathsf{Prop}$, and we use the following abbreviations:
\begin{align*}
  \neg\varphi:&=\varphi\rightarrow\bot,\quad\varphi\lor\psi:=\neg\varphi\rightarrow\psi,\quad\varphi\land\psi:=\neg(\varphi\rightarrow\neg\psi),\\
  \varphi\leftrightarrow\psi:&=(\varphi\rightarrow\psi)\land(\psi\rightarrow\varphi),\quad\top:=\bot\rightarrow\bot,\quad\Box\varphi:=\neg\Diamond\neg\varphi.
\end{align*}
A set $\Lambda$ of formulae is called a \emph{normal modal logic} if it contains all propositional tautologies, the axiom $K:=\Box(p\to q)\to(\Box p\to\Box q)$, and the dual axiom $Dual:=\Diamond p\leftrightarrow\neg\Box\neg p$, and is closed under Modus Ponens (MP), Necessitation (N), and Uniform Substitution (US).
Note that when $\Diamond$ is taken as primitive, the axiom $Dual$ is independent of the other axioms and rules (cf. [\citen{thomason2018}, \citen{blackburnDeRijkeVenema2001}]).
In other words, the dual axiom amounts to $\Diamond p\leftrightarrow\Diamond\neg\neg p$, and the axiom $K$ and necessitation give replacement of provable equivalents under the defined $\Box$, while replacement under the primitive $\Diamond$ requires a further principle.

For a formula $\varphi$, we write $\vdash_{\Lambda}\varphi$ to mean that $\varphi\in\Lambda$.

$K$ is defined as the smallest normal modal logic, and $\Lambda+\Sigma$ denotes the smallest normal logic containing $\Lambda\cup\Sigma$ for a set of formulae $\Sigma$.
When $\Sigma=\{\varphi\}$, $\Lambda+\varphi$ denotes $\Lambda+\Sigma$.

Here are the names for some particular modal formulae:
\begin{align*}
  T:&=\Box p\to p,\qquad
  4:=\Box p\to\Box\Box p,\qquad
  D:=\Box p\to\Diamond p,\qquad
  .2:=\Diamond\Box p\to\Box\Diamond p,\\
  ad_m:&=\Diamond p_1\land\cdots\land\Diamond p_m\to\Diamond(\Diamond p_1\land\cdots\land\Diamond p_m)\quad (m=1,2,\ldots),
\end{align*}
and the names for some modal logics ($K4:=K+4$):
$$S4.2=(K4+T)+.2,\quad D4.2=(K4+D)+.2,\quad OI.2=D4.2+ad_2.$$

\subsection{Semantics}
A \emph{Kripke model} is a triple $M=(W,R,V)$, where $W$ is a non-empty set of worlds (or points), $R$ is a binary relation on $W$ ($R\subseteq W\times W$), and $V$ is a valuation function $V:\mathsf{Prop}\to 2^W$.
For a model $M=(W,R,V)$, we call the pair $F=(W,R)$ a \emph{Kripke frame}.
The notation $x\in M$ (or $x\in F$) means $x\in W$.
The sign $\models$ denotes the truth at a point of a model, i.e. for formulae $\varphi,\psi$ and a propositional variable $p$, it is defined inductively as
\begin{align*}
  M,w\models p&\iff w\in V(p),\\
  M,w\not\models \bot&,\\
  M,w\models\varphi\rightarrow\psi&\iff M,w\not\models\varphi\ \text{or}\ M,w\models \psi,\\
  M,w\models\Diamond\varphi&\iff \text{there exists }v\in W\ \text{such that}\  wRv\ \text{and}\ M,v\models\varphi.
\end{align*}
The notation $M\models \varphi$ means that $M,w\models \varphi$ holds for any world $w\in W$.
Also, the notation $F\models\varphi$ means that $(F,V)\models\varphi$ holds for any valuation function $V:\mathsf{Prop}\to 2^W$ (i.e. validity in a Kripke frame).

For a class of frames $\mathcal{F}$, the notation $L(\mathcal{F})$ is defined as the set of all formulae that are valid in each frame $F\in \mathcal{F}$.
When $\mathcal{F}=\{F\}$, $L(F)$ denotes $L(\mathcal{F})$.

\subsection{Notation for completeness}
Let $\Lambda$ be a normal modal logic, $\Gamma$ be a set of formulae, and $\mathcal{F}$ be a class of frames in this subsection.

The notation $M,w\models\Gamma$ denotes $M,w\models\varphi$ for any $\varphi\in\Gamma$.
We write $\Gamma \vdash_\Lambda \varphi$ if there exists a finite subset $\Delta \subseteq \Gamma$ such that $\bigwedge \Delta \to \varphi \in \Lambda$ (where $\bigwedge \emptyset := \top$).
For a formula $\varphi$, $\varphi$ is said to be an $\mathcal{F}$-consequence of $\Gamma$ (denoted by $\Gamma\models_{\mathcal{F}}\varphi$) if for any frame $F=(W,R)\in\mathcal{F}$, valuation function $V$, and world $w\in W$, $(F,V),w\models\Gamma$ implies $(F,V),w\models\varphi$.

A set of formulae $\Gamma$ is said to be \emph{$\Lambda$-inconsistent} if $\Gamma\vdash_{\Lambda}\bot$ holds, and $\Gamma$ is said to be \emph{$\Lambda$-consistent} if $\Gamma\not\vdash_{\Lambda}\bot$, i.e. $\not\vdash_{\Lambda}\bigwedge\Delta\rightarrow\bot$ holds for any finite subset $\Delta\subseteq\Gamma$.
When $\Gamma=\{\varphi\}$, a formula $\varphi$ is also said to be $\Lambda$-consistent if $\Gamma$ is $\Lambda$-consistent.
In addition, $\Gamma$ is said to be a \emph{maximal $\Lambda$-consistent set} if $\Gamma$ is $\Lambda$-consistent and $\varphi\in\Gamma$ or $\neg\varphi\in\Gamma$ holds for any formula $\varphi$.

A set of formulae $\Gamma$ is said to be \emph{satisfiable} on a frame $F=(W,R)$ if there exists a valuation function $V:\mathsf{Prop}\to2^W$ and a world $w\in W$ such that $(F,V),w\models\Gamma$.
Also, $\Gamma$ is said to be satisfiable on a class of frames $\mathcal{F}$ if there exists a frame $F\in\mathcal{F}$ such that $\Gamma$ is satisfiable on $F$.

First, $\Lambda$ is said to be \emph{weakly complete} for $\mathcal{F}$ if $\mathcal{F}\models\varphi\implies\varphi\in \Lambda$ holds for any formula $\varphi$.
Second, $\Lambda$ is said to be \emph{strongly complete} for $\mathcal{F}$ if $\Gamma\models_{\mathcal{F}}\varphi\implies\Gamma\vdash_{\Lambda}\varphi$ holds for any set of formulae $\Gamma\cup\{\varphi\}$.
Lastly, $\Lambda$ is said to be \emph{sound} for $\mathcal{F}$ if $\vdash_\Lambda\varphi\implies\mathcal{F}\models\varphi$ holds for any formula $\varphi$.

\subsection{Frame properties}
It is well-known that the formulae $T,4,D,.2$ correspond to reflexivity, transitivity, seriality, and confluence (or weak directedness) of a Kripke frame, respectively.

\emph{Directedness} on a frame $F=(W,R)$ means $\forall x,y\in W\ \exists z\in W\ (xRz\ \text{and}\  yRz)$.

\begin{definition}\label{def:m-density}
  Let $m\geq1$ be an integer.
A frame $F=(W,R)$ is said to be \emph{$m$-dense} if the following frame condition holds:
$$\forall x,y_1,\ldots,y_m\in W\left(\bigwedge_{i=1}^{m}xRy_i\implies\exists z\in W\left(xRz\ \text{and} \ \bigwedge_{i=1}^{m}zRy_i\right)\right).$$
\end{definition}
The axiom $ad_m$ corresponds to $m$-density by Sahlqvist's theorem (cf. [\citen{blackburnDeRijkeVenema2001}]).
\begin{lemma}\label{lem:ad-m}
  For any integer $m\geq1$, 2-density implies $m$-density on any transitive frame.
\end{lemma}
\begin{proof}
  If $m\geq2$, we obtain $m$-density by repeatedly using 2-density on any transitive frame.
  If $m=1$, we easily show that 2-density implies 1-density (i.e. density).
\end{proof}

\subsection{Notation for a frame}
For a frame $F=(W,R)$, let $R(x):=\{y\in W\mid xRy\}$ and $R(V):=\bigcup_{x\in V}R(x)$.
A transitive frame $F=(W,R)$ is said to be rooted if there exists a root $w_0\in W$ that satisfies $W=\{w_0\}\cup R(w_0)$.

For a transitive frame $F=(W,R)$, the equivalence relation $\sim_R$ is defined as $x\sim_Ry\iff x=y\ \text{or}\ (xRy\ \text{and}\ yRx)$.
An equivalence class under the equivalence relation $\sim_R$ is said to be a \emph{cluster}.

A world $c\in W$ is said to be a \emph{final point} if $wRc$ holds for any $w\in W$.
We call the cluster containing a final point $c$ a \emph{final cluster}.

For a model $M=(W,R,V)$ and a non-empty subset $W'\subseteq W$, the \emph{submodel} $M'=(W',R',V')$ is defined as
$$
R'=R\cap(W'\times W'),\qquad
V'(p)=V(p)\cap W'.
$$
If $R(x)\subseteq W'$ for any $x\in W'$, then $M'$ is called a \emph{generated submodel} of $M$, and we refer to $F'=(W',R')$ as the generated subframe.
When $R$ is transitive, a \emph{cone} $\mathrm{Cone}_R(a)$ is defined as a generated subframe on $\{a\}\cup R(a)$ or a set $\{a\}\cup R(a)$.

\subsection{Minkowski spacetime}
Now, recall the definition of \emph{causal} and \emph{chronological} future relations in $n$-dimensional Minkowski spacetime $\mathbb{R}^n$, where $n\geq2$.
\begin{definition}\label{def:Minkowski-relations}
  For vectors $x,y\in\mathbb{R}^n$, binary relations $\leq$ (causal) and $<$ (chronological) are defined as follows:
\begin{align*}
  x\leq y&\iff\sum_{k=1}^{n-1}(y_k-x_k)^2\leq(y_n-x_n)^2\ \text{and}\ x_n\leq y_n,\\
  x<y&\iff\sum_{k=1}^{n-1}(y_k-x_k)^2<(y_n-x_n)^2\ \text{and}\ x_n<y_n.
\end{align*}
\end{definition}
In the next two sections, the frame $F_n$ denotes $(\mathbb{R}^n,\leq)$ and $(\mathbb{R}^n,<)$, respectively.

\begin{figure}[H]
  \centering
  \vspace{-4mm}
  \begin{tikzpicture}[scale=1.4,>=Stealth,every node/.style={font=\small}]
    \begin{scope}[shift={(2.5,0)}]
      \draw[->] (-1.55,0) -- (1.8,0) node[right] {space};
      \fill[pattern=north east lines,pattern color=black] (-2.0,2.0) -- (0,0) -- (2.0,2.0) -- cycle;
      \draw[->] (0,-0.15) -- (0,2.25) node[above] {time};
      \draw[thick] (0,0) -- (-2.0,2.0);
      \draw[thick] (0,0) -- (2.0,2.0);
      \fill (0,0) circle (2.0pt);
      \node at (0,-0.5) {$\leq:\ $reflexive, less than or equal to light speed};
    \end{scope}
    \begin{scope}[shift={(7.5,0)}]
      \draw[->] (-1.55,0) -- (1.8,0) node[right] {space};
      \fill[pattern=north east lines,pattern color=black] (-2.0,2.0) -- (0,0) -- (2.0,2.0) -- cycle;
      \draw[->] (0,-0.15) -- (0,2.25) node[above] {time};
      \draw[dashed,thick] (0,0) -- (-2.0,2.0);
      \draw[dashed,thick] (0,0) -- (2.0,2.0);
      \draw[fill=white,thick] (0,0) circle (2.2pt);
      \node at (0,-0.5) {$<:\ $irreflexive, less than light speed};
    \end{scope}
  \end{tikzpicture}
  \caption{The light cones in the frames $(\mathbb{R}^2,\leq)$ and $(\mathbb{R}^2,<)$.}
  \label{fig:le-and-lt-two-dimension}
\end{figure}
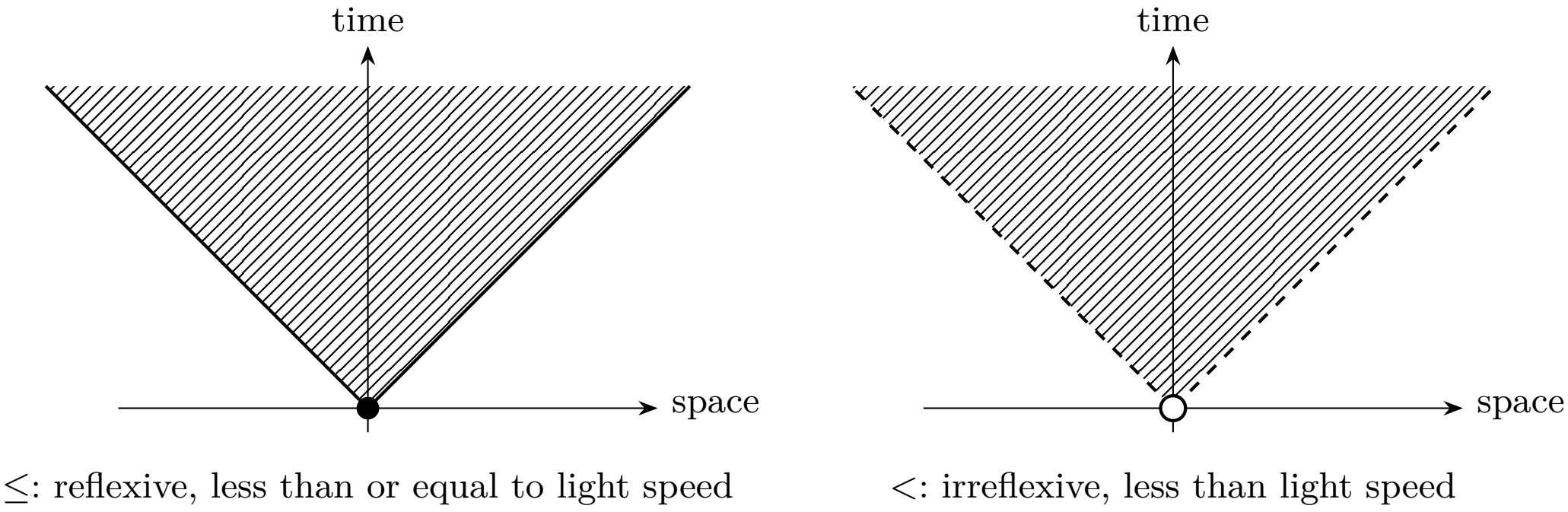

In the case of $n=2$, the successor sets (light cones in physics) $R(x)$ for $R\in\{\leq,<\}$ are shown in Figure~\ref{fig:le-and-lt-two-dimension}.
When the cone whose apex is $x$ includes $y$, there is a causal relationship for $\leq$ and $<$.
These differences come from whether each cone includes its boundary (and apex) or not.
The weak completeness results $L(\mathbb{R}^n,\leq)=S4.2$ and $L(\mathbb{R}^n,<)=OI.2$ are well-known theorems (cf. [\citen{goldblatt1980}, \citen{shapirovskyShehtman2003}]).
The goal of this paper is to extend their theorems to strong completeness with respect to $(\mathbb{R}^n,\leq)$ and $(\mathbb{R}^n,<)$.

\subsection{Common lemmas}
The standard and well-known lemmas and concepts are shown below.
\begin{proposition}\label{prop:completeness-satisfiable}
  Let $\Lambda$ be a normal modal logic and $\mathcal{F}$ be a class of frames.
  A normal modal logic $\Lambda$ is strongly complete for $\mathcal{F}$ if and only if every $\Lambda$-consistent set of formulae $\Gamma$ is satisfiable on $\mathcal{F}$.
\end{proposition}
\begin{lemma}\label{lem:generated-truth}
  Let $M'$ be a generated submodel of $M$.
  For any $x\in W'$ and formula $\varphi$, the following holds: $$M',x\models\varphi\iff M,x\models\varphi.$$
\end{lemma}
\begin{definition}\label{def:p-morphism}
  Let $F=(W,R)$ and $F'=(W',R')$ be frames.
  A morphism $f:W\to W'$ (also denoted by $f:F\to F'$) is said to be a $p$-morphism if it satisfies the following two conditions (Forth and Back):
  \begin{enumerate}[(1)]
    \item For any $x,y\in W$, if $xRy$ then $f(x)R'f(y)$.
    \item For any $x\in W$ and $y'\in W'$, if $f(x)R'y'$, then there is some $y\in W$ such that $xRy$ and $f(y)=y'$.
  \end{enumerate}
\end{definition}
\begin{lemma}\label{lem:p-morphism-image}
  A map $f:F\to F'$ is a $p$-morphism if and only if $f(R(x))=R'(f(x))$ holds for any $x\in W$.
\end{lemma}
\begin{lemma}\label{lem:p-morphism-composition}
  The composition of surjective $p$-morphisms is a surjective $p$-morphism.
\end{lemma}
\begin{lemma}\label{lem:pull-back}
  Let $f:F\to G$ be a surjective $p$-morphism.
  For any model $(G,V)$ on a frame $G$, the pullback valuation function is defined as $V^f(p):=f^{-1}(V(p))$.
  For any formula $\varphi$ and any point $x\in F$, the following equivalence holds: $$(F,V^f),x\models\varphi\iff (G,V),f(x)\models\varphi.$$
  In particular, if $\Gamma$ is satisfiable on $G$, then $\Gamma$ is satisfiable on $F$.
\end{lemma}
\begin{proof}
  By structural induction.
  The only nontrivial case is $\varphi=\Diamond\psi$.
  The implication from left to right is clear due to the induction hypothesis and Forth condition of $f$.
  The implication from right to left is clear due to the induction hypothesis and Back condition of $f$.

  Suppose that $\Gamma$ is satisfiable on $G$.
  There exists a valuation function $V$ and a world $w\in G$ such that $(G,V),w\models\Gamma$.
  For any $\varphi\in\Gamma$, $(G,V),w\models\varphi$ holds.
  Since the $p$-morphism $f$ is surjective, there exists a world $v\in F$ such that $f(v)=w$.

  Thus, it follows that $(G,V),f(v)\models\varphi\iff (F,V^f),v\models\varphi$.
  We conclude that $\Gamma$ is satisfiable on $F$.
\end{proof}
\begin{lemma}\label{lem:cone-directed}
  A serial, transitive, and confluent frame's cone is directed.
\end{lemma}
Let $\Lambda$ be a normal modal logic.
By Lindenbaum's Lemma, for any $\Lambda$-consistent set $\Gamma$, there exists a maximal $\Lambda$-consistent set $\Gamma^+$ such that $\Gamma\subseteq\Gamma^+$.
A $\Lambda$-canonical model $M^\Lambda=(W^\Lambda,R^\Lambda,V^\Lambda)$ is defined as follows:
\begin{enumerate}[(1)]
  \item $W^\Lambda=\{\Gamma\mid\Gamma\ \text{is a maximal}\ \Lambda\text{-consistent set}\}$,
  \item $\Gamma R^\Lambda \Sigma\iff$ For any $\varphi$,\ if $\Box\varphi\in\Gamma$ then $\varphi\in\Sigma$,
  \item $\Gamma\in V^\Lambda(p)\iff p\in\Gamma$.
\end{enumerate}
\begin{lemma}\label{lem:canonical-relation}
  $xR^\Lambda y\iff\{\varphi\mid\Box\varphi\in x\}\subseteq y\iff\{\Diamond\varphi\mid\varphi\in y\}\subseteq x$
\end{lemma}
The following is the standard truth lemma (cf. [\citen{blackburnDeRijkeVenema2001}]).
\begin{lemma}\label{lem:truth}
  For a formula $\varphi$ and a maximal $\Lambda$-consistent set $\Gamma$, the following equivalence holds: $$M^\Lambda,\Gamma\models\varphi\iff\varphi\in\Gamma.$$
\end{lemma}
We have the following properties of the canonical relation $R^\Lambda$ by the canonicity of $T,4,D,.2$ and $ad_2$.
\begin{lemma}\label{lem:canonical-properties}
  If $T\in\Lambda$, then $R^\Lambda$ is reflexive.
  If $4\in\Lambda$, then $R^\Lambda$ is transitive.
  If $D\in\Lambda$, then $R^\Lambda$ is serial.
  If $.2\in\Lambda$, then $R^\Lambda$ is confluent.
  If $ad_2\in\Lambda$, then $R^\Lambda$ is 2-dense.
\end{lemma}
\begin{lemma}\label{lem:diamond-consistent}
  For a maximal $\Lambda$-consistent set $\Gamma'$, if $\Diamond\psi\in\Gamma'$ then $\psi$ is $\Lambda$-consistent.
\end{lemma}
\begin{proof}
  Let $\Gamma'$ be a maximal $\Lambda$-consistent set.
  Suppose that $\Diamond\psi\in\Gamma'$ and $\psi$ is $\Lambda$-inconsistent.

  We have $\psi\to\bot\in\Lambda$, i.e. $\vdash_\Lambda\neg\psi$.
  Due to Necessitation, it follows that $\vdash_\Lambda\Box\neg\psi$, i.e. $\vdash_\Lambda\neg\Diamond\psi$.
  Thus, $\neg\Diamond\psi\in\Lambda\subseteq\Gamma'$ holds.
  Therefore, $\Diamond\psi\not\in\Gamma'$ because $\Gamma'$ is a maximal $\Lambda$-consistent set.

  However, this contradicts $\Diamond\psi\in\Gamma'$.
  It follows that $\psi$ is $\Lambda$-consistent.
\end{proof}
To obtain an at most countable model, we use a form of selective filtration (cf. [\citen{shapirovskyShehtman2003}, Definition 5 and Lemma 6]) that preserves all formulae.
\begin{lemma}\label{lem:selective-truth}
  Let $M'=(W',R',V')$ be a submodel of $M=(W,R,V)$.
  For every point $x\in W'$ and every formula $\Diamond\psi$, suppose that the following condition holds:
  $$M,x\models\Diamond\psi\implies \exists y\in W'(xRy\ \text{and}\ M,y\models\psi).$$
  Then, $M',x\models\varphi\iff M,x\models\varphi$ holds for any $x\in W'$ and formula $\varphi$.
\end{lemma}
\begin{proof}
  By structural induction.
  The only nontrivial case is $\varphi=\Diamond\psi$.
  The implication from left to right is clear due to the induction hypothesis and the definition of submodel.
  We show the implication from right to left.

  Suppose that $M,x\models\Diamond\psi$.
  Since $x\in W'$, there exists $y_{x,\psi}\in W'$ such that $xRy_{x,\psi}$ and $M,y_{x,\psi}\models\psi$.
  It follows that $M',y_{x,\psi}\models\psi$ due to the induction hypothesis.
  So, we obtain $M',x\models\Diamond\psi$.
\end{proof}
It follows by Goldblatt [\citen{goldblatt1980}, Theorem 5] and Shapirovsky--Shehtman (cf. [\citen{shapirovskyShehtman2003}, the proof of Theorem 17]) that:
\begin{lemma}\label{lem:appendix-projection}
  For any integer $n\geq2$, the projection $\pi:\mathbb{R}^{n+1}\to\mathbb{R}^n$ that deletes the first component of an input vector is defined by $\pi(x_1,x_2,\ldots,x_{n+1})=(x_2,\ldots,x_{n+1})$.
  The projection $\pi$ is a surjective $p$-morphism with respect to both $\leq$ and $<$.
\end{lemma}
\begin{corollary}\label{cor:Fn_to_F2_p-mor}
  There exist surjective $p$-morphisms $(\mathbb{R}^n,\leq)\to(\mathbb{R}^2,\leq)$ and $(\mathbb{R}^n,<)\to(\mathbb{R}^2,<)$ for every $n\geq2$.
\end{corollary}
\begin{proof}
  It follows by Lemma \ref{lem:appendix-projection} and Lemma \ref{lem:p-morphism-composition}.
\end{proof}

\subsection{Binary trees}

The binary relation $\preceq$ on a set $B=\{0,1\}^\ast$ containing all finite sequences of bits (including the empty string $\varepsilon$) is defined by the prefix relation, i.e. for any $x,y\in B$, $$x\preceq y\iff\ \text{there exists a finite sequence}\ z\in B\ \text{such that}\ y=xz.$$ Then, the frame $\mathcal{B}=(B,\preceq)$ is said to be an infinite binary tree frame.

Generally, for a frame $F = (W, R)$ and a non-empty set $C$ disjoint from $W$, we define the frame $$F + C := (W \cup C, R \cup ((W \cup C) \times C)).$$ Note that no element of $C$ is related to any element of $W$.
When no misunderstanding can occur, we continue to denote the extended relation on $F+C$ by $R$.

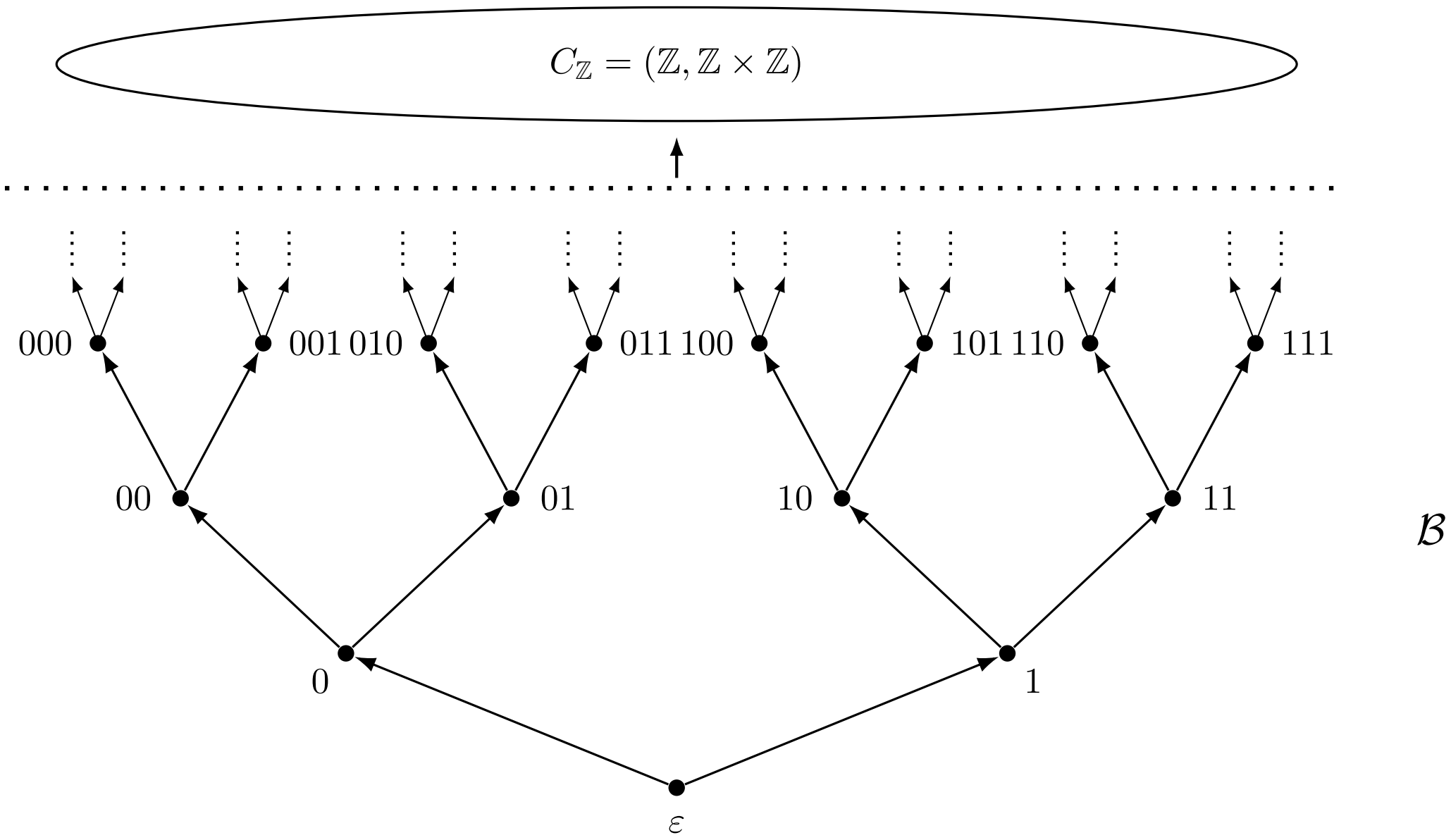
\begin{figure}[H]
  \centering
  \vspace{-2mm}
  \begin{tikzpicture}[
    scale=0.97, every node/.style={transform shape},
    bnode/.style={circle, fill=black, inner sep=1.6pt},
    edge_arr/.style={-{Latex[length=2mm, width=1.4mm]}, semithick},
    cont_arr/.style={-{Latex[length=1.5mm, width=1.1mm]}, thin}
    ]

    \node[bnode, label={[below=2pt]below:$\varepsilon$}] (e) at (0,0) {};

    \node[bnode, label={[below left=-1pt]below left:$0$}] (n0) at (-3.2, 1.3) {};
    \node[bnode, label={[below right=-1pt]below right:$1$}] (n1) at (3.2, 1.3) {};

    \draw[edge_arr] (e) -- (n0);
    \draw[edge_arr] (e) -- (n1);

    \node[bnode, label={[left=2pt]left:$00$}] (n00) at (-4.8, 2.8) {};
    \node[bnode, label={[right=2pt]right:$01$}] (n01) at (-1.6, 2.8) {};
    \node[bnode, label={[left=2pt]left:$10$}] (n10) at (1.6, 2.8) {};
    \node[bnode, label={[right=2pt]right:$11$}] (n11) at (4.8, 2.8) {};

    \draw[edge_arr] (n0) -- (n00);
    \draw[edge_arr] (n0) -- (n01);
    \draw[edge_arr] (n1) -- (n10);
    \draw[edge_arr] (n1) -- (n11);

    \node[bnode, label={[left=1pt]left:$ 000$}] (n000) at (-5.6, 4.3) {};
    \node[bnode, label={[right=1pt]right:$001$}] (n001) at (-4.0, 4.3) {};
    \node[bnode, label={[left=1pt]left:$010$}] (n010) at (-2.4, 4.3) {};
    \node[bnode, label={[right=1pt]right:$ 011$}] (n011) at (-0.8, 4.3) {};
    \node[bnode, label={[left=1pt]left:$ 100$}] (n100) at (0.8, 4.3) {};
    \node[bnode, label={[right=1pt]right:$ 101$}] (n101) at (2.4, 4.3) {};
    \node[bnode, label={[left=1pt]left:$ 110$}] (n110) at (4.0, 4.3) {};
    \node[bnode, label={[right=1pt]right:$ 111$}] (n111) at (5.6, 4.3) {};

    \draw[edge_arr] (n00) -- (n000);
    \draw[edge_arr] (n00) -- (n001);
    \draw[edge_arr] (n01) -- (n010);
    \draw[edge_arr] (n01) -- (n011);
    \draw[edge_arr] (n10) -- (n100);
    \draw[edge_arr] (n10) -- (n101);
    \draw[edge_arr] (n11) -- (n110);
    \draw[edge_arr] (n11) -- (n111);

    \foreach \x in {-5.6, -4.0, -2.4, -0.8, 0.8, 2.4, 4.0, 5.6} {
    \draw[cont_arr] (\x, 4.3) -- (\x-0.25, 4.95);
    \draw[cont_arr] (\x, 4.3) -- (\x+0.25, 4.95);
    \draw[dotted, thick] (\x-0.25, 5.05) -- (\x-0.25, 5.45);
    \draw[dotted, thick] (\x+0.25, 5.05) -- (\x+0.25, 5.45);
    }

    \node[font=\large] at (7.3, 2.5) {$\mathcal{B}$};

    \draw[loosely dotted, very thick] (-6.5, 5.8) -- (6.5, 5.8);
    \draw[-{Latex[length=1.8mm, width=1.3mm]}, thick] (0, 5.9) -- (0, 6.3);

    \draw[semithick] (0, 7.0) ellipse (6.0cm and 0.55cm);
    \node at (0, 7.0) {$C_{\mathbb{Z}} = (\mathbb{Z}, \mathbb{Z} \times \mathbb{Z})$};

  \end{tikzpicture}
  \caption{The binary tree $\mathcal{B} = (B, \preceq)$ with the final cluster $C_{\mathbb{Z}}$.
  It was first introduced in [\citen{goldblatt1980}].
  Note that the actual relation $\preceq$ is obtained by taking the reflexive transitive closure in this figure.}
  \label{fig:binary_tree_B}
\end{figure}

Consider the set of integers $\mathbb{Z}$ such that $\mathbb{Z}\cap B=\emptyset$.
Let a binary tree with the final cluster $\mathcal{B}^+=(B\cup\mathbb{Z},\preceq)$ be $\mathcal{B}+\mathbb{Z}$.
It is shown in Figure~\ref{fig:binary_tree_B}.

Let $B'=B\sqcup\{x^-\mid x\in B\}$.
Now, the black-and-white binary tree $I_2$ is defined as follows.
A frame $I_2=(B',\preceq)$ has black nodes (reflexive points) denoted by $x$ and white nodes (irreflexive points) denoted by $x^-$.
The relation $\preceq$ is the transitive closure of the reflexive edges in all black nodes and the relations $x^-\preceq x$ and $x\preceq(xi)^-$ for any $x\in B$ and bit $i\in\{0,1\}$.
Also, let $I_2^+:=I_2+\mathbb{Z}$ such that $\mathbb{Z}\cap B'=\emptyset$.
It is shown in Figure~\ref{fig:bw_binary_tree_I2}.
\begin{figure}[H]
  \centering
  \vspace{-2mm}
  \begin{tikzpicture}[
    scale=0.97, yscale=0.9, every node/.style={transform shape},
    bnode/.style={circle, fill=black, inner sep=1.6pt},
    wnode/.style={circle, draw=black, fill=white, semithick, inner sep=1.6pt},
    edge_arr/.style={-{Latex[length=1.8mm, width=1.3mm]}, semithick},
    cont_arr/.style={-{Latex[length=1.5mm, width=1.1mm]}, thin}
    ]

    \node[bnode, label=above:{$\varepsilon$}] (e) at (0,0) {};
    \node[wnode, label=below:{$\varepsilon^-$}] (we) at (0,-0.75) {};
    \draw[edge_arr] (we) -- (e);

    \node[wnode, label={[below left=-1pt]below left:$0^-$}] (w0) at (-1.6, 0.75) {};
    \node[wnode, label={[below right=-1pt]below right:$1^-$}] (w1) at (1.6, 0.75) {};
    \node[bnode, label={[below left=-1pt]below left:$0$}] (n0) at (-3.2, 1.5) {};
    \node[bnode, label={[below right=-1pt]below right:$1$}] (n1) at (3.2, 1.5) {};

    \draw[edge_arr] (e) -- (w0);
    \draw[edge_arr] (w0) -- (n0);
    \draw[edge_arr] (e) -- (w1);
    \draw[edge_arr] (w1) -- (n1);

    \node[wnode, label={[left=1pt]left:$00^-$}] (w00) at (-4.0, 2.35) {};
    \node[wnode, label={[right=1pt]right:$01^-$}] (w01) at (-2.4, 2.35) {};
    \node[wnode, label={[left=1pt]left:$10^-$}] (w10) at (2.4, 2.35) {};
    \node[wnode, label={[right=1pt]right:$ 11^-$}] (w11) at (4.0, 2.35) {};

    \node[bnode, label={[left=2pt]left:$00$}] (n00) at (-4.8, 3.2) {};
    \node[bnode, label={[right=2pt]right:$01$}] (n01) at (-1.6, 3.2) {};
    \node[bnode, label={[left=2pt]left:$10$}] (n10) at (1.6, 3.2) {};
    \node[bnode, label={[right=2pt]right:$11$}] (n11) at (4.8, 3.2) {};

    \draw[edge_arr] (n0) -- (w00); \draw[edge_arr] (w00) -- (n00);
    \draw[edge_arr] (n0) -- (w01); \draw[edge_arr] (w01) -- (n01);
    \draw[edge_arr] (n1) -- (w10); \draw[edge_arr] (w10) -- (n10);
    \draw[edge_arr] (n1) -- (w11); \draw[edge_arr] (w11) -- (n11);

    \node[wnode, label={[left=0pt]left:$000^-$}] (w000) at (-5.2, 4.05) {};
    \node[wnode, label={[right=0pt]right:$ 001^-$}] (w001) at (-4.4, 4.05) {};
    \node[wnode, label={[left=0pt]left:$010^-$}] (w010) at (-2.0, 4.05) {};
    \node[wnode, label={[right=0pt]right:$011^-$}] (w011) at (-1.2, 4.05) {};
    \node[wnode, label={[left=0pt]left:$ 100^-$}] (w100) at (1.2, 4.05) {};
    \node[wnode, label={[right=0pt]right:$ 101^-$}] (w101) at (2.0, 4.05) {};
    \node[wnode, label={[left=0pt]left:$110^-$}] (w110) at (4.4, 4.05) {};
    \node[wnode, label={[right=0pt]right:$ 111^-$}] (w111) at (5.2, 4.05) {};

    \node[bnode, label={[left=0pt]left:$000$}] (n000) at (-5.6, 4.9) {};
    \node[bnode, label={[right=0pt]right:$001$}] (n001) at (-4.0, 4.9) {};
    \node[bnode, label={[left=0pt]left:$010$}] (n010) at (-2.4, 4.9) {};
    \node[bnode, label={[right=0pt]right:$011$}] (n011) at (-0.8, 4.9) {};
    \node[bnode, label={[left=0pt]left:$ 100$}] (n100) at (0.8, 4.9) {};
    \node[bnode, label={[right=0pt]right:$101$}] (n101) at (2.4, 4.9) {};
    \node[bnode, label={[left=0pt]left:$ 110$}] (n110) at (4.0, 4.9) {};
    \node[bnode, label={[right=0pt]right:$111$}] (n111) at (5.6, 4.9) {};

    \draw[edge_arr] (n00) -- (w000); \draw[edge_arr] (w000) -- (n000);
    \draw[edge_arr] (n00) -- (w001); \draw[edge_arr] (w001) -- (n001);
    \draw[edge_arr] (n01) -- (w010); \draw[edge_arr] (w010) -- (n010);
    \draw[edge_arr] (n01) -- (w011); \draw[edge_arr] (w011) -- (n011);
    \draw[edge_arr] (n10) -- (w100); \draw[edge_arr] (w100) -- (n100);
    \draw[edge_arr] (n10) -- (w101); \draw[edge_arr] (w101) -- (n101);
    \draw[edge_arr] (n11) -- (w110); \draw[edge_arr] (w110) -- (n110);
    \draw[edge_arr] (n11) -- (w111); \draw[edge_arr] (w111) -- (n111);

    \foreach \x in {-5.6, -4.0, -2.4, -0.8, 0.8, 2.4, 4.0, 5.6} {
    \draw[cont_arr] (\x, 4.9) -- (\x-0.25, 5.55);
    \draw[cont_arr] (\x, 4.9) -- (\x+0.25, 5.55);
    \draw[dotted, thick] (\x-0.25, 5.65) -- (\x-0.25, 6.05);
    \draw[dotted, thick] (\x+0.25, 5.65) -- (\x+0.25, 6.05);
    }

    \node[font=\large] at (7.3, 2.8) {$I_2$};

    \draw[loosely dotted, very thick] (-6.5, 6.4) -- (6.5, 6.4);
    \draw[-{Latex[length=1.8mm, width=1.3mm]}, thick] (0, 6.5) -- (0, 6.9);

    \draw[semithick] (0, 7.6) ellipse (6.0cm and 0.55cm);
    \node at (0, 7.6) {$C_{\mathbb{Z}} = (\mathbb{Z}, \mathbb{Z} \times \mathbb{Z})$};

  \end{tikzpicture}
  \caption{The black-and-white binary tree $I_2 = (B', \preceq)$ with the final cluster $C_{\mathbb{Z}}$.
  It is obtained from the tree in [\citen{shapirovskyShehtman2003}] by adding the white root $\varepsilon^-$ immediately before $\varepsilon$.
  Note that the actual relation $\preceq$ is obtained by taking the transitive closure in this figure.}
  \label{fig:bw_binary_tree_I2}
\end{figure}
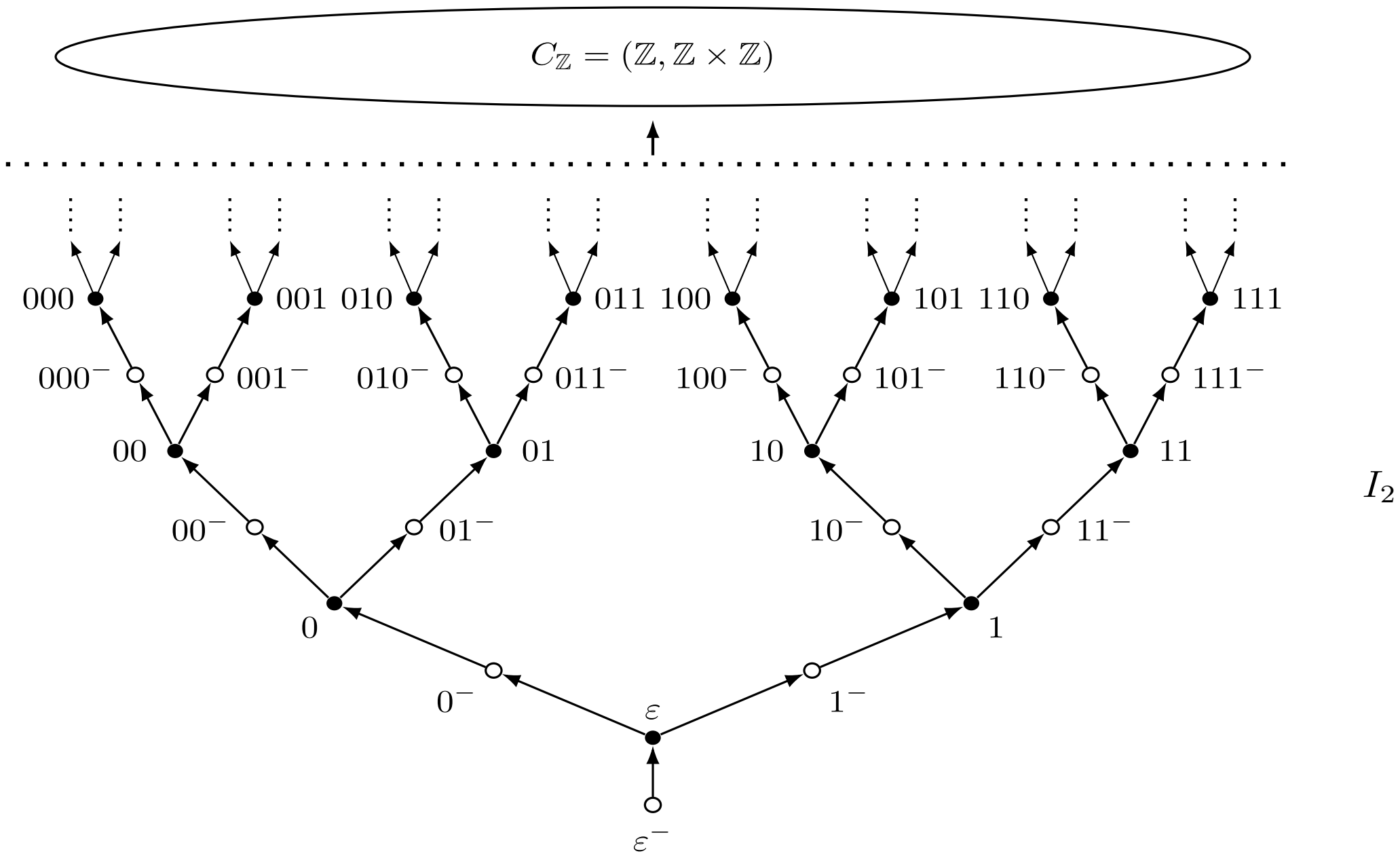
\begin{lemma}\label{lem:white-black-futures}
  In the frames $I_2$ and $I_2^+$, $\preceq(x^-)=\preceq(x)$ for any black node $x\in B$.
\end{lemma}
\begin{proof}
  The only generating edge out of $x^-$ is $x^-\preceq x$ in $I_2$.
  Hence, $\preceq(x^-)=\{x\}\cup\preceq(x)=\preceq(x)$ holds since $x$ is reflexive.
  Proceeding to $I_2^+$ adds precisely $\mathbb{Z}$ to both successor sets.
\end{proof}
\begin{lemma}\label{lem:terminal-extension-general}
  Let $F=(W,R)$ and $F'=(W',R')$ be frames.
  Let a map $f: F\to F'$ be a surjective $p$-morphism.
  The final clusters $\mathcal{C}$ and $\mathcal{C}'$ are defined as $\mathcal{C}=(C,C\times C)$ and $\mathcal{C}'=(C',C'\times C')$.
  If $C$ is a countably infinite set, and $C'$ is a non-empty at most countable set, then there exists a surjective $p$-morphism $g:F+C\to F'+C'$.
\end{lemma}
\begin{proof}
  Since $C$ is countably infinite and $C'$ is non-empty and at most countable, there exists a surjection $\eta:C\to C'$.
  A morphism $g$ is defined as follows.
  For any $x\in F+C$, let
  $$g(x):=\begin{cases}
    f(x)\quad (x\in F),\\
    \eta(x)\quad (x\in C).
  \end{cases}$$
  \begin{enumerate}[(1)]
    \item Suppose $xRy$.
    We show that the Forth condition of $g$ holds, i.e. $g(x)R'g(y)$.
    \begin{enumerate}[(a)]
      \item If $x,y\in F$, this follows from the Forth condition of $f$.
      \item If $x\in F$ and $y\in C$, since $\eta(y)\in C'$, it follows that $g(x)R'g(y)$.
      \item If $x,y\in C$, since $\eta(x),\eta(y)\in C'$, it follows that $g(x)R'g(y)$.
      \item If $x\in C$ and $y\in F$, this contradicts the definition of $F+C$.
    \end{enumerate}
    \item Fix $x\in W\cup C$ and $v\in W'\cup C'$ and suppose $g(x)R'v$.
    We show that the Back condition of $g$ holds, i.e. there exists $y\in R(x)$ such that $g(y)=v$.
    \begin{enumerate}[(a)]
      \item If $x\in F$ and $v\in F'$, this follows from the Back condition of $f$.
      \item If $x\in F$ and $v\in C'$, since $\eta$ is a surjection, there exists $y\in C$ such that $\eta(y)=v$.
      Since $y\in C$, it follows that $g(y)=v$ due to the definition of $g$ and $xRy$ due to the definition of $F+C$.
      \item If $x\in C$ and $v\in C'$, just as in the previous case, there exists $y\in C$ such that $\eta(y)=v$, $g(y)=v$ and $xRy$.
      \item If $x\in C$ and $v\in F'$, since $g(x)\in C'$, this contradicts $g(x)R'v$.
    \end{enumerate}
  \end{enumerate}
  It is clear that $g$ is surjective.
\end{proof}

\section{\texorpdfstring{Strong completeness of $S4.2$ with respect to $(\mathbb{R}^n,\leq)$}{Strong completeness of S4.2 with respect to (ℝⁿ, ≤)}}

In this section, let $\Lambda$ be a normal modal logic and let $F_n:=(\mathbb{R}^n,\leq)$.
Also, let $\Gamma$ be a $\Lambda$-consistent set.

We can establish soundness by checking reflexivity, transitivity, and confluence of $F_n$.
\begin{proposition}\label{prop:le-soundness}
  The normal modal logic $S4.2$ is sound for the frame $F_n$.
\end{proposition}
\subsection{\texorpdfstring{A surjective $p$-morphism from a cone to the binary tree $\mathcal{B}^+$}{A surjective p-morphism from a cone to the binary tree B+}}

First, we define a fractal subdivision of the triangle with apex $(0,-1)$ in $\mathbb{R}^2$ in order to construct a surjective $p$-morphism from a cone to the binary tree $\mathcal{B}^+$.

Let $C^\varepsilon:=(0,-1)$, $A^\varepsilon:=(-1,0)$, and $B^\varepsilon:=(1,0)$ in the real plane.
Let $\nabla^\varepsilon$ be the closed triangular region $A^\varepsilon B^\varepsilon C^\varepsilon$ with the entire top segment $A^\varepsilon B^\varepsilon$ (including its endpoints $A^\varepsilon$ and $B^\varepsilon$) removed.

We index the triangles by finite integer sequences.
The empty sequence is denoted by $\varepsilon$, and $(\sigma,m)$ means the sequence obtained by appending $m\in\mathbb{Z}$ to $\sigma$, e.g. if $\sigma=01,m=1$, then $(\sigma,m)$ means the integer sequence $011$.
Suppose that $\nabla^\sigma$ has been defined.
For each integer $m$, a point $S^\sigma_m$ on the $x$-axis is defined as follows:
\begin{enumerate}[(1)]
  \item Let $S^\sigma_0$ be the midpoint of $A^\sigma B^\sigma$.
  \item For any integer $m>0$, let $S^\sigma_m$ be the midpoint of $S^\sigma_{m-1}B^\sigma$.
  \item For any integer $m<0$, let $S^\sigma_m$ be the midpoint of $A^\sigma S^\sigma_{m+1}$.
\end{enumerate}
For example, $S^\varepsilon_m=\left(\frac{m}{|m|} \left(1-\left(\frac{1}{2}\right)^{|m|}\right),0\right)$ for any integer $m\ne0$, and $S^\varepsilon_0=(0,0)$.
Let $S^\sigma_m=A^{\sigma,m+1}=B^{\sigma,m}$.

Let $C^{\sigma,m}$ be the lower vertex of the isosceles right triangle with hypotenuse $A^{\sigma,m}B^{\sigma,m}$.
Let $\nabla^{\sigma,m}$ be the corresponding closed triangular region with its entire top segment (including its endpoints) removed.
We iterate this construction inside each of these child triangles.
For later use, let $K^\sigma$ be the union region of the two closed segments $A^\sigma C^\sigma$ and $C^\sigma B^\sigma$.

Each child triangle has height at most one quarter of that of its parent triangle when the $x$-axis is taken as its base.
Thus, the height of $\nabla^\sigma$ is at most $4^{-|\sigma|}$, where $|\sigma|$ denotes the length of $\sigma$, e.g. the height of $\nabla^\varepsilon$ is $1$, the heights of $\nabla^{0}$ and $\nabla^{1}$ are $\frac{1}{4}$, and the height of $\nabla^{2}$ is $\frac{1}{8}$.
Since $s_2<0$ holds for every $s=(s_1,s_2)\in\nabla^\varepsilon$, there is a longest sequence $\sigma_s$ such that $s\in\nabla^{\sigma_s}$.
It is unique because these triangles that are indexed by distinct sequences of the same length are disjoint.

Next, we define the assignment to the binary tree.
For an integer sequence $\sigma=(m_1,\ldots,m_k)$, let $\tau_\sigma$ be the binary sequence obtained by taking each element of $\sigma$ modulo $2$ (i.e. $\tau_\sigma\in\{0,1\}^\ast$), and let $\tau_\varepsilon:=\varepsilon$.
\begin{definition}\label{def:le-geometric-map}
  For any point $s\in\nabla^\varepsilon$, let $h(s):=\tau_{\sigma_s}$.
\end{definition}
In other words, we take the longest index of a triangle containing $s$ and convert it into a binary sequence of bits.
Thus, the part of $\nabla^\sigma$ outside all its child triangles is assigned to $\tau_\sigma$, including its two segments $A^\sigma C^\sigma$ and $C^\sigma B^\sigma$ (i.e. the region $K^\sigma$) below the $x$-axis.
Figure~\ref{fig:subdivision_le} and Figure~\ref{fig:subdivision_le_recursive} show the overall assignment and an assignment in a recursive step, respectively.

\newcommand{\tcSubdivision}{%
\draw[dotted,thick] (-6,0) -- (6,0);
\draw[thick] (-6,0) -- (0,-6) -- (6,0);
\foreach \c/\q/\w in {0/1/0.6pt,-3.75/0.125/0.35pt,
-1.5/0.25/0.35pt,1.5/0.25/0.35pt,3.75/0.125/0.35pt}{
\begin{scope}[shift={(\c,0)},scale=\q]
  \draw[line width=\w]
  (-5.625,0) -- (-5.4375,-0.1875) -- (-5.25,0) -- (-4.875,-0.375) -- (-4.5,0) -- (-3.75,-0.75) -- (-3,0) -- (-1.5,-1.5) -- (0,0) -- (1.5,-1.5) -- (3,0) -- (3.75,-0.75) -- (4.5,0) -- (4.875,-0.375) -- (5.25,0) -- (5.4375,-0.1875) -- (5.625,0);
  \draw[dotted] (-5.94,-0.03) -- (-5.68,-0.03);
  \draw[dotted] (5.68,-0.03) -- (5.94,-0.03);
\end{scope}
} }

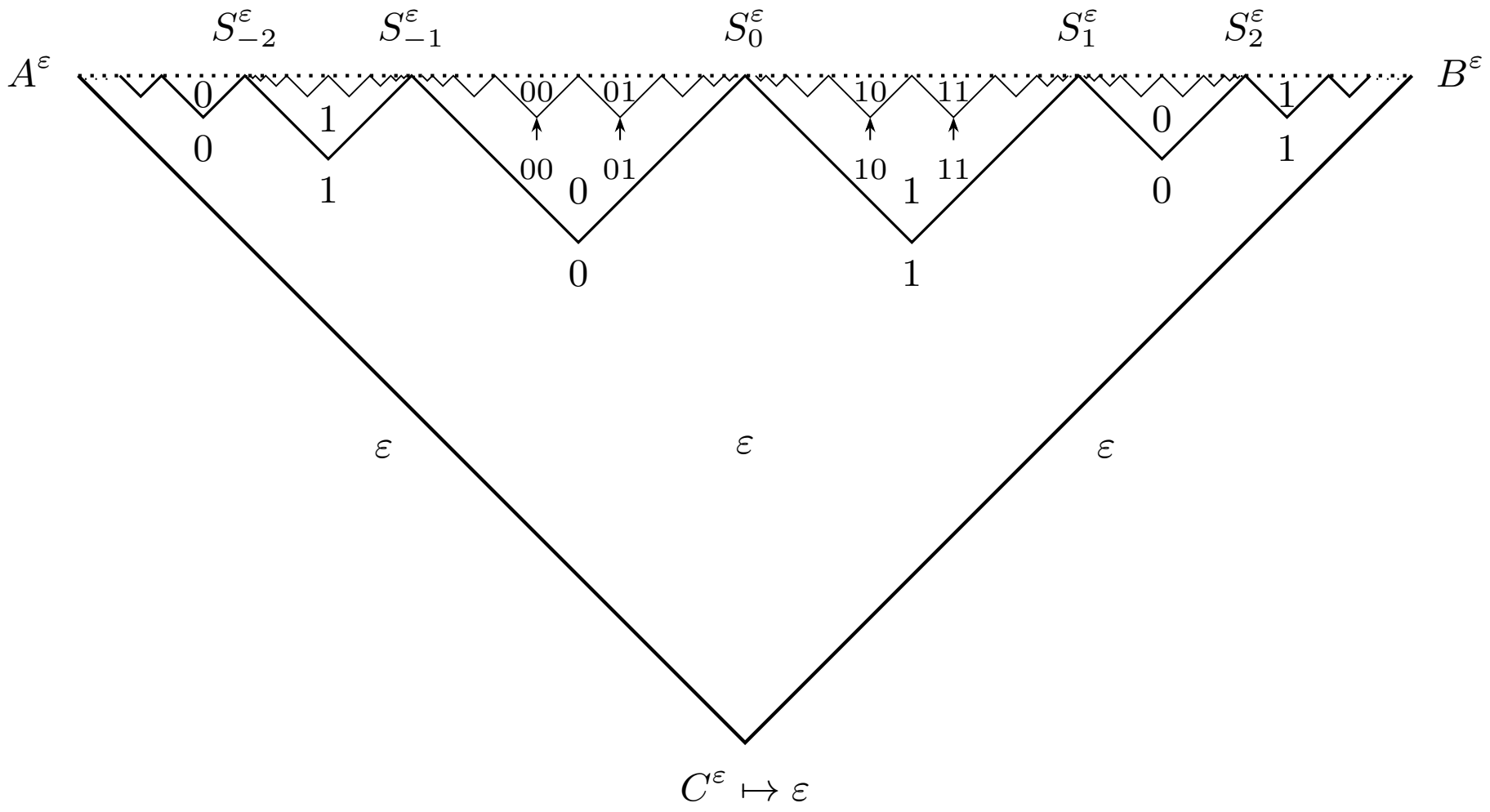
\begin{figure}[H]
  \centering
  \vspace{-3mm}
  \begin{tikzpicture}[x=0.9cm,y=0.9cm,
    every node/.style={font=\small,text height=1.6ex,text depth=0.4ex},
    tcvalue/.style={anchor=base,inner sep=1pt},
    tcboundary/.style={anchor=north,inner sep=1pt}]
    \tcSubdivision
    \node[left=2pt] at (-6,0) {$A^\varepsilon$};
    \node[right=2pt] at (6,0) {$B^\varepsilon$};
    \node[below=3pt] at (0,-6) {$C^\varepsilon\mapsto\varepsilon$};
    \foreach \m/\x in {-2/-4.5,-1/-3,0/0,1/3,2/4.5}
    \node[above=3pt] at (\x,0) {$S^\varepsilon_{\m}$};
    \node at (0,-3.3) {$\varepsilon$};
    \node[below left=1pt] at (-3,-3) {$\varepsilon$};
    \node[below right=1pt] at (3,-3) {$\varepsilon$};
    \foreach \x/\y/\v/\lb/\rb in {
    1.5/-1.5/-1.15/0/1,3.75/-0.75/-0.50/1/0,4.875/-0.375/-0.28/0/1}{
    \foreach \s/\b in {-1/\lb,1/\rb}{
    \node[tcvalue] at ({\s*\x},\v) {$\b$};
    \node[tcboundary,yshift=-2pt] at ({\s*\x},\y) {$\b$};
    }
    }
    \foreach \x/\lb/\rb in {1.875/00/11,1.125/01/10}{
    \foreach \s/\b in {-1/\lb,1/\rb}{
    \node[tcvalue,font=\scriptsize] at ({\s*\x},-0.23) {$\b$};
    \draw[thin,-{Stealth[length=1.2mm,width=0.85mm]}]
    ({\s*\x},-0.58) -- ({\s*\x},-0.375);
    \node[tcboundary,font=\scriptsize] at ({\s*\x},-0.61) {$\b$};
    }
    }
  \end{tikzpicture}
  \caption{The subdivision of $\nabla^\varepsilon$ and the assignment $h$.
  Labels inside a triangle give the assignment on the part outside its children; its two sloping sides below the $x$-axis have the same value.
  The dotted top side is excluded.
  Only some stages and values are shown.}
  \label{fig:subdivision_le}
\end{figure}

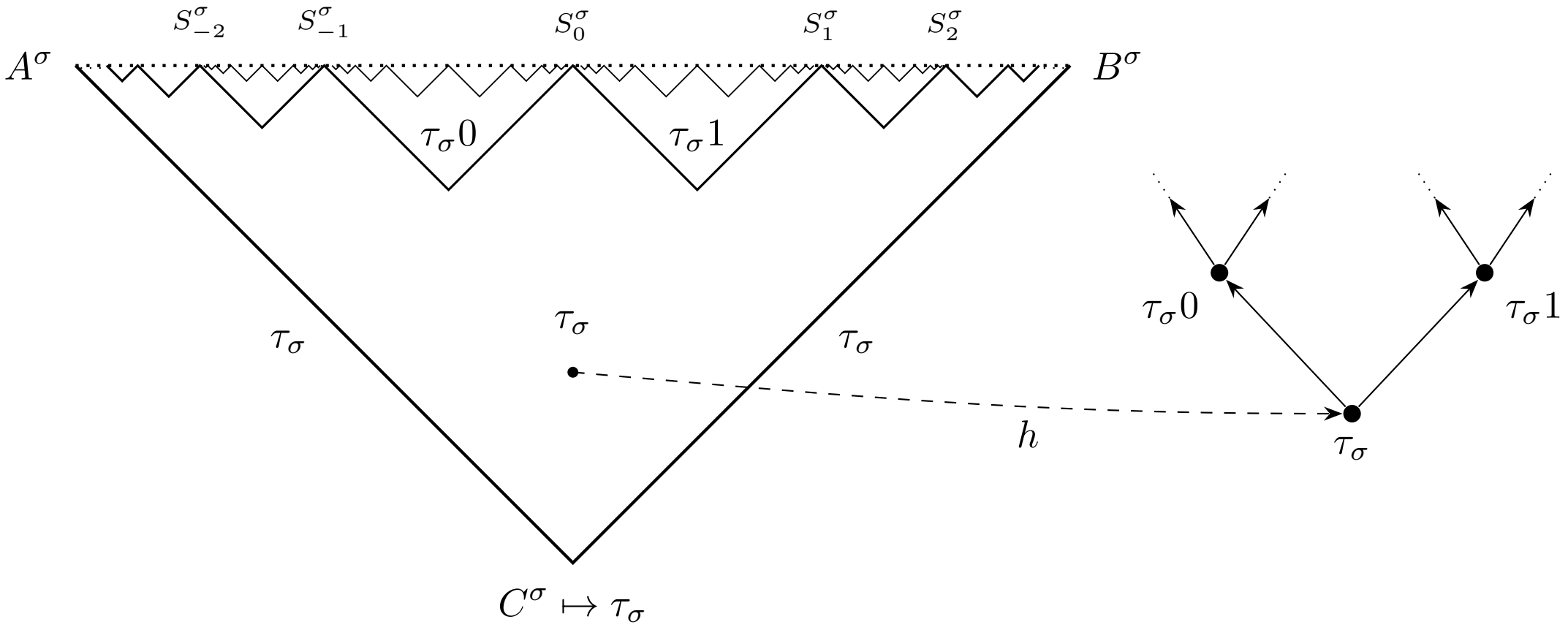
\begin{figure}[H]
  \centering
  \vspace{-4mm}
  \begin{tikzpicture}[x=0.75cm,y=0.75cm,>=Stealth,
    every node/.style={font=\normalsize},
    tcnode/.style={circle,fill=black,inner sep=1.6pt}]
    \tcSubdivision
    \node[left=2pt] at (-6,0) {$A^\sigma$};
    \node[right=2pt] at (6,0) {$B^\sigma$};
    \node[below=3pt] at (0,-6) {$C^\sigma\mapsto\tau_\sigma$};
    \foreach \m/\x in {-2/-4.5,-1/-3,0/0,1/3,2/4.5}
    \node[above=3pt,font=\scriptsize] at (\x,0) {$S^\sigma_{\m}$};
    \node at (0,-3.1) {$\tau_\sigma$};
    \node[below left=1pt] at (-3,-3) {$\tau_\sigma$};
    \node[below right=1pt] at (3,-3) {$\tau_\sigma$};
    \foreach \x/\b in {-1.5/0,1.5/1}
      \node at (\x,-0.85) {$\tau_\sigma\b$};
    \node[tcnode,label=below:{$\tau_\sigma$}]
    (tcroot) at (9.4,-4.2) {};
    \node[tcnode,label=below left:{$\tau_\sigma0$}]
    (tcleft) at (7.8,-2.5) {};
    \node[tcnode,label=below right:{$\tau_\sigma1$}]
    (tcright) at (11,-2.5) {};
    \draw[->] (tcroot) -- (tcleft);
    \draw[->] (tcroot) -- (tcright);
    \foreach \p/\x in {tcleft/7.8,tcright/11}{
    \draw[->] (\p) -- ({\x-0.6},-1.6);
    \draw[->] (\p) -- ({\x+0.6},-1.6);
    \draw[dotted] ({\x-0.6},-1.6) -- ({\x-0.8},-1.3);
    \draw[dotted] ({\x+0.6},-1.6) -- ({\x+0.8},-1.3);
    }
    \fill (0,-3.7) circle (1.4pt);
    \draw[->,dashed] (0,-3.7) to[out=-5,in=180]
    node[pos=0.6,below] {$h$} (tcroot.west);
  \end{tikzpicture}
  \caption{The recursive step inside $\nabla^\sigma$ and the corresponding subtree of $\mathcal{B}$.
  For example, the two central children are indexed by $(\sigma,0)$ and $(\sigma,1)$.
  After its own children are removed, $\nabla^{\sigma,m}$ is mapped to $\tau_\sigma\widetilde{m}$, where $\widetilde{m}\equiv m\pmod{2}$.}
  \label{fig:subdivision_le_recursive}
\end{figure}

\begin{lemma}\label{lem:le-triangle-map}
  The map $h:(\nabla^\varepsilon,\leq)\to\mathcal{B}$ defined in Definition~\ref{def:le-geometric-map} is a surjective $p$-morphism.
\end{lemma}
\begin{proof}
  First, we check the Forth condition of $h$.
  Suppose that $x,y\in\nabla^\varepsilon$ and $x\leq y$.
  Each $\nabla^\sigma$ is the part of the causal future (i.e. the light cone) of $C^\sigma$ below the $x$-axis.
  We have $y\in\nabla^{\sigma_x}$ since $C^{\sigma_x}\leq x\leq y$ and $y_2<0$, where $y=(y_1,y_2)$.
  Thus, $\sigma_x$ is a prefix of $\sigma_y$.
  Since taking each element modulo $2$ preserves prefixes, $h(x)\preceq h(y)$ holds in the binary tree $\mathcal{B}$.

  Next, we check the Back condition of $h$.
  Fix $x\in\nabla^\varepsilon$ and put $\sigma=\sigma_x$.
  Choose $m$ so that $x$ lies between the vertical lines through $C^{\sigma,m}$ and $C^{\sigma,m+1}$, including points on either line (Figure~\ref{fig:le-triangle-back}).
  Since $x$ belongs to neither child triangle, it lies strictly below the broken line $C^{\sigma,m}S_m^\sigma C^{\sigma,m+1}$, whose sides have slopes $1$ and $-1$.
  Thus, $S_m^\sigma$ lies in the relative interior of the segment where the cone of $x$ meets the $x$-axis.
  Points $u$ and $v$ on the two sloping sides sufficiently close to $S_m^\sigma$ from below therefore satisfy $x\leq u$ and $x\leq v$.
  Neither point belongs to a child of its triangle, and $m$ and $m+1$ have different parities, so $h(u)$ and $h(v)$ are $h(x)0$ and $h(x)1$ in some order.
  Iteration gives the Back condition for every proper descendant of $h(x)$ by transitivity, and $x$ itself witnesses the reflexive case.

  Finally, $h(C^\varepsilon)=\varepsilon$.
  Every node of $\mathcal{B}$ is a successor of the root $\varepsilon$, so the Back condition gives surjectivity.
\end{proof}
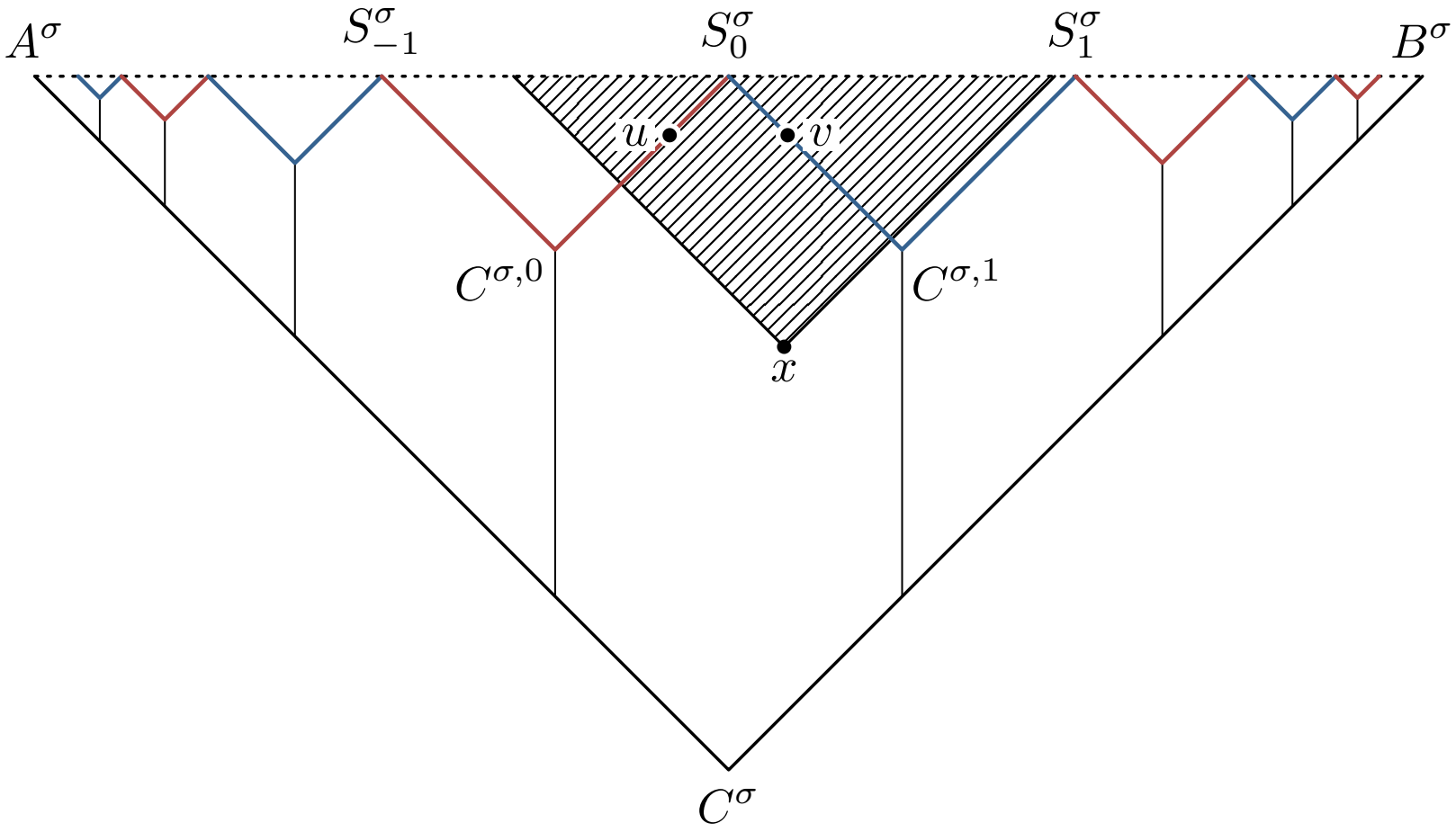
\begin{figure}[htbp]
  \centering
  \vspace{-2mm}
  \begin{tikzpicture}[x=5.1cm,y=5.1cm,line cap=round,line join=round,
    every node/.style={font=\normalsize,inner sep=1.7pt},
    even/.style={draw=evenred,solid,line width=.85pt},
    odd/.style={draw=oddblue,solid,line width=.85pt}]
    \definecolor{evenred}{RGB}{174,68,65}
    \definecolor{oddblue}{RGB}{53,98,144}
    \coordinate (x) at (.08,-.39);
    \coordinate (u) at (-.085,-.085);
    \coordinate (v) at (.085,-.085);
    \fill[pattern=north east lines,pattern color=black]
      (x)--(-.31,0)--(.47,0)--cycle;
    \draw[black,solid,line width=.6pt] (-.31,0)--(x)--(.47,0);
    \draw[black,dotted,line width=.65pt] (-1,0)--(1,0);
    \draw[black,line width=.65pt] (-1,0)--(0,-1)--(1,0);
    \foreach \lo/\hi/\parity in {
      -.9375/-.875/odd,-.875/-.75/even,-.75/-.5/odd,-.5/0/even,
      0/.5/odd,.5/.75/even,.75/.875/odd,.875/.9375/even}{
      \pgfmathsetmacro{\midpointx}{(\lo+\hi)/2}
      \pgfmathsetmacro{\apext}{(\lo-\hi)/2}
      \draw[black,line width=.38pt]
        (\midpointx,\apext)--(\midpointx,{abs(\midpointx)-1});
      \draw[\parity] (\lo,0)--(\midpointx,\apext)--(\hi,0);
    }
    \foreach \s/\m in {-.5/-1,0/0,.5/1}
      \node[above=2pt] at (\s,0) {$S^\sigma_{\m}$};
    \node[above=2pt] at (-1,0) {$A^\sigma$};
    \node[above=2pt] at (1,0) {$B^\sigma$};
    \node[below=2pt] at (0,-1) {$C^\sigma$};
    \node[below left] at (-.25,-.25) {$C^{\sigma,0}$};
    \node[below right] at (.25,-.25) {$C^{\sigma,1}$};
    \fill[black] (x) circle[radius=1.5pt];
    \node[below=1pt] at (x) {$x$};
    \foreach \p/\anchor/\offset in {u/east/-3pt,v/west/3pt}{
      \filldraw[black,draw=white,line width=1pt] (\p) circle[radius=2pt];
      \node[anchor=\anchor,fill=white,inner sep=1.2pt,
        xshift=\offset] at (\p) {$\p$};
    }
  \end{tikzpicture}
  \caption{The Back condition in Lemma~\ref{lem:le-triangle-map}.
  The strip containing $x$ determines $S^\sigma_0$.
  The hatched cone of $x$ contains $u\in K^{\sigma,0}$ (red) and $v\in K^{\sigma,1}$ (blue).}
  \label{fig:le-triangle-back}
\end{figure}

Let $\mathcal{C}_\leq:=\mathrm{Cone}_{\leq}(C^\varepsilon)=\{x\in\mathbb{R}^2\mid C^\varepsilon\leq x\}$ be the \emph{$\leq$-Cone} with apex $C^\varepsilon$.
Its part below the $x$-axis is $\nabla^\varepsilon$.
We extend the domain of $h$ to $\mathcal{C}_\leq$, using the same symbol.
Let $x=(x_1,x_2)\in\mathcal{C}_\leq\setminus\nabla^\varepsilon$ and $h(x):=\lfloor x_1\rfloor$, where $\lfloor x_1\rfloor$ is regarded as a point of the final cluster $\mathbb{Z}$ of $\mathcal{B}^+$.

\begin{proposition}\label{prop:le-cone-map}
  The extended map $h:(\mathcal{C}_\leq,\leq)\to\mathcal{B}^+$ is a surjective $p$-morphism.
\end{proposition}
\begin{proof}
  The Forth condition for two points below the $x$-axis follows by Lemma~\ref{lem:le-triangle-map}.
  In all other cases, the second point must be assigned to the final cluster, so the Forth condition follows from the definition of $\mathcal{B}^+$.

  For the Back condition, take $x=(x_1,x_2)\in\mathcal{C}_\leq$ and $v\in B\cup\mathbb{Z}$ such that $h(x)\preceq v$.
  If $v\in B$, then $x_2<0$, and we can apply Lemma~\ref{lem:le-triangle-map}.
  If $v=k\in\mathbb{Z}$, then we choose $T\geq0$ with $T>x_2+|k-x_1|$ and let $y:=(k,T)$.
  Then $x\leq y$, $y\in\mathcal{C}_\leq$, and $h(y)=k$.
  Thus, the Back condition of $h$ holds.
  Surjectivity of $h$ is clear.
\end{proof}

\subsection{\texorpdfstring{A surjective $p$-morphism from $\mathcal{B}^+$ to an at most countable frame}{A surjective p-morphism from B+ to an at most countable frame}}

The existence of a surjective $p$-morphism from $\mathcal{B}$ onto any at most countable rooted reflexive transitive frame is known (cf. [\citen{bezhanishviliGabelaiaLuceroBryan2015}, Lemma 5.2]).
However, we provide a different proof by using an explicit counter system and a reset operation to unify it with a construction of a map $I_2^+\to F$ in Section 4.

Let $F'=(W',R')$ be a rooted, reflexive, transitive, and at most countable frame.
Let $F:=F'+C$ with a non-empty at most countable final cluster $C$.
Let $w_0\in W'$ be the root of $F$ and $F'$.
For any world $w\in W'$, we can take a numbering surjection $\theta_w:\mathbb{N}\to R'(w)$, where $\mathbb{N}=\{0,1,2,\ldots\}$ is the set of all natural numbers.
\begin{definition}\label{def:le-assignment}
  We define a map $g:\mathcal{B}\to F'$, a counter $\kappa:B\to\mathbb{N}$, and a classification of each node as normal or special in $\mathcal{B}$ by induction as follows:
  \begin{enumerate}[(1)]
    \item Let $g(\varepsilon):=w_0$ and $\kappa(\varepsilon)=0$.
    Let $\varepsilon$ be a normal node in $\mathcal{B}$.
    \item Fix $x\in\mathcal{B}$.
    Suppose that $g(x)$ and $\kappa(x)$ are already defined as $g(x):=w$ and $\kappa(x):=k$.
    \begin{enumerate}
      \item When $x$ is a normal node, let $g(x0):=w$, $\kappa(x0):=k+1$, $g(x1):=w$, and $\kappa(x1):=k$.
      In addition, let $x0$ be a normal node, and let $x1$ be a special node.
      \item When $x$ is a special node, let $g(x0):=\theta_w(k)$, $\kappa(x0):=0$, $g(x1):=w$, and $\kappa(x1):=0$.
      In addition, let $x0$ and $x1$ be normal nodes.
    \end{enumerate}
  \end{enumerate}
  These rules are shown in Figure~\ref{fig:map_g_assignment_rule}.
\end{definition}
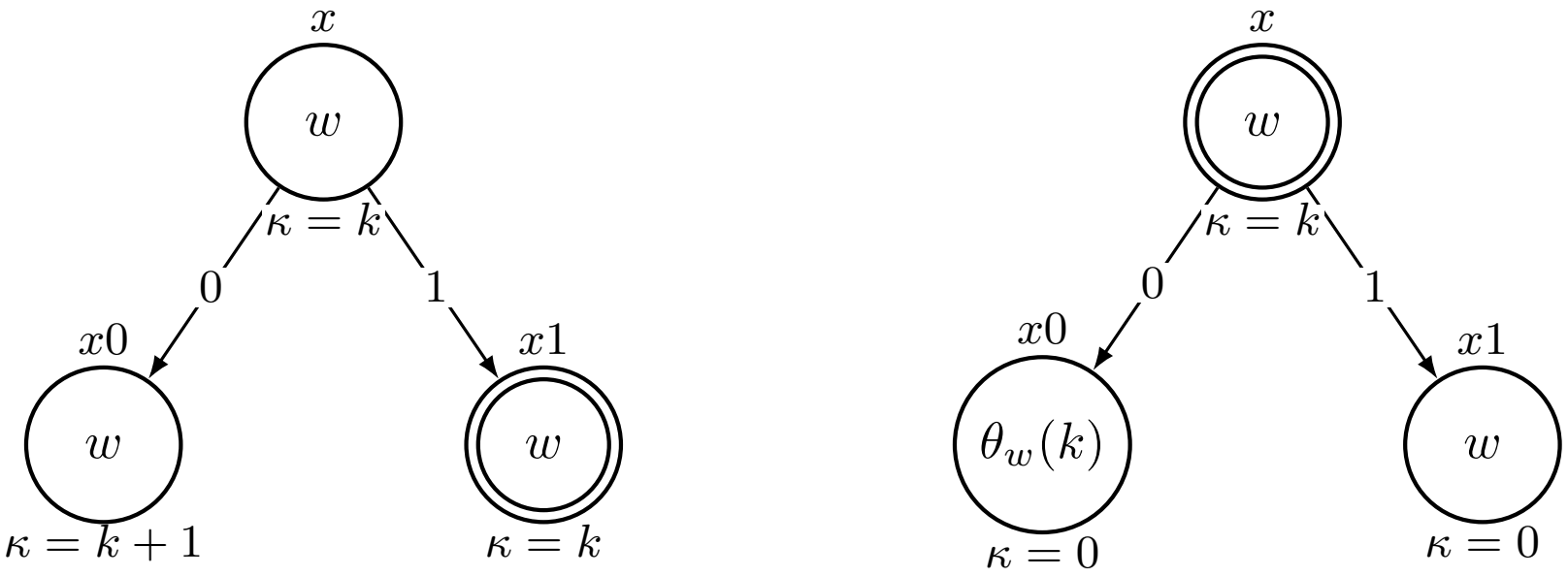
\begin{figure}[H]
  \centering
  \vspace{-5mm}
  \begin{tikzpicture}[binary/size=30pt,
    binary/label/.append style={font=\small}]
    \AssignmentNode{normal}{-3.2,0}{w}{x}{\kappa=k}
    \AssignmentNode{normal0}{-4.7,-2.2}{w}{x0}{\kappa=k+1}
    \AssignmentNode[binary/special]{normal1}{-1.7,-2.2}{w}{x1}{\kappa=k}
    \AssignmentNode[binary/special]{special}{3.2,0}{w}{x}{\kappa=k}
    \AssignmentNode[minimum size=34pt]{special0}{1.7,-2.2}{\theta_w(k)}{x0}{\kappa=0}
    \AssignmentNode{special1}{4.7,-2.2}{w}{x1}{\kappa=0}
    \begin{scope}[on background layer]
      \foreach \p in {normal,special}{
      \draw[binary/edge] (\p) -- node[binary/bit,pos=0.52] {$0$} (\p0);
      \draw[binary/edge] (\p) -- node[binary/bit,pos=0.52] {$1$} (\p1);
      }
    \end{scope}
  \end{tikzpicture}
  \caption{The assignment rule in Definition~\ref{def:le-assignment} (2).
  A circle node is normal, and a double circle node is special.}
  \label{fig:map_g_assignment_rule}
\end{figure}
For example, let $W'=\{w_0,c\}\cup\{v_i\mid i\in\mathbb{N}\}$ and $$R'=\{(w_0,w_0),(v_0,c),(c,c),(w_0,c)\}\cup\{(v_i,v_i)\mid i\in\mathbb{N}\}\cup\{(w_0,v_i)\mid i\in\mathbb{N}\}.$$
Choose $\theta_{w_0}(0)=w_0$, $\theta_{w_0}(1)=v_0$, $\theta_{w_0}(2)=v_1$, $\theta_{w_0}(3)=c$ and $\theta_{w_0}(i+2)=v_i$ for $i\geq2$.
Let $\theta_{v_0}(0)=v_0$, $\theta_{v_0}(k+1)=\theta_c(k)=c$ and $\theta_{v_i}(k)=v_i$ for any $k\in\mathbb{N}$ and $i\geq1$.
The assignment of $g$ is shown in Figures~\ref{fig:map_g_example}~and~\ref{fig:map_g_subtrees}.

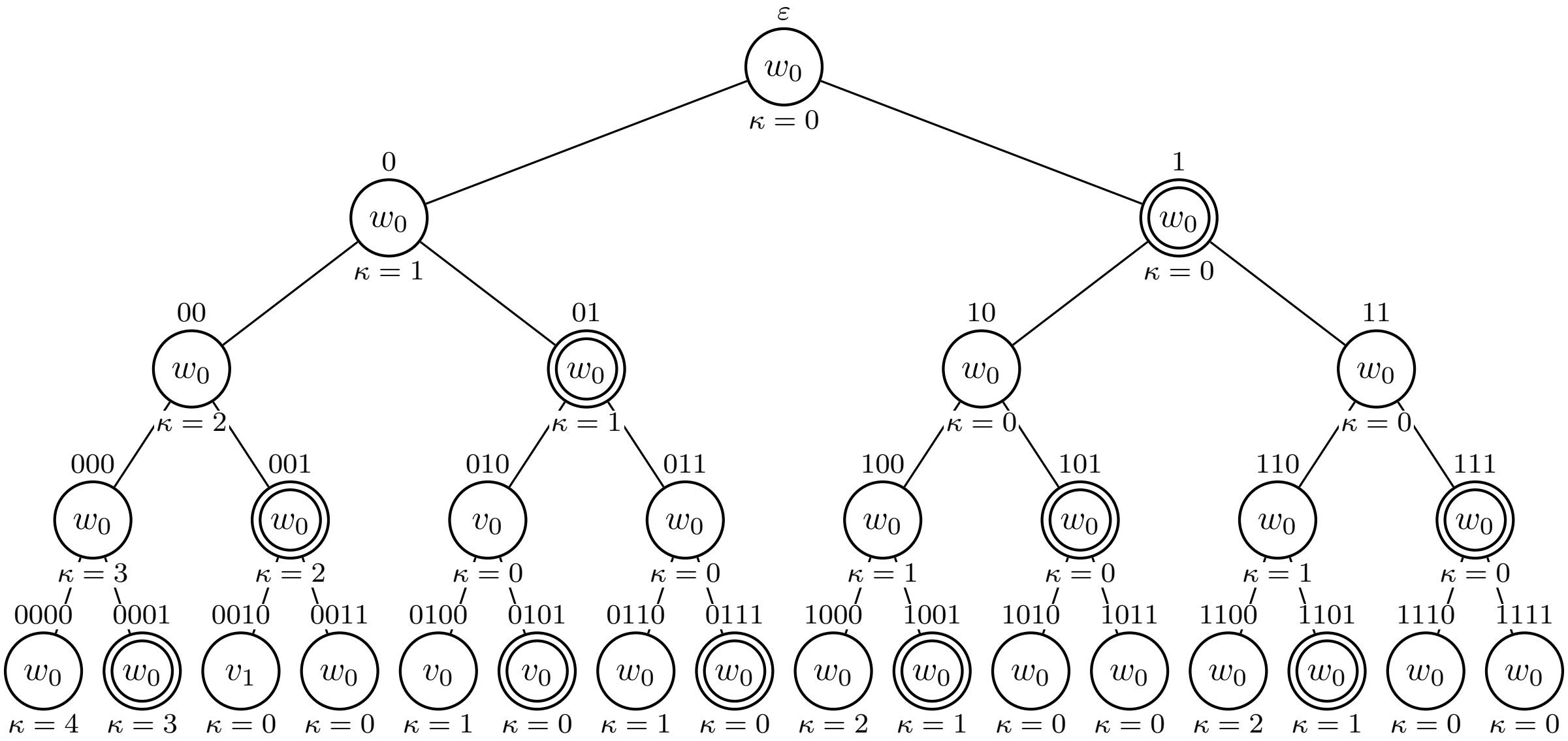
\begin{figure}[H]
  \centering
  \vspace{-3mm}
  \begin{tikzpicture}[xscale=1.0,yscale=1.53]
    \newcommand{\MakeNode}[7]{%
    \AssignmentNode[#4]{n-#1}{#2,#3}{#5}{#6}{#7}%
    }

    \MakeNode{eps}{0}{0}{binary/normal}{w_0}{\varepsilon}{\kappa=0}

    \MakeNode{0}{-4}{-1}{binary/normal}{w_0}{0}{\kappa=1}
    \MakeNode{1}{4}{-1}{binary/special}{w_0}{1}{\kappa=0}

    \MakeNode{00}{-6}{-2}{binary/normal}{w_0}{00}{\kappa=2}
    \MakeNode{01}{-2}{-2}{binary/special}{w_0}{01}{\kappa=1}
    \MakeNode{10}{2}{-2}{binary/normal}{w_0}{10}{\kappa=0}
    \MakeNode{11}{6}{-2}{binary/normal}{w_0}{11}{\kappa=0}

    \MakeNode{000}{-7}{-3}{binary/normal}{w_0}{000}{\kappa=3}
    \MakeNode{001}{-5}{-3}{binary/special}{w_0}{001}{\kappa=2}
    \MakeNode{010}{-3}{-3}{binary/normal}{v_0}{010}{\kappa=0}
    \MakeNode{011}{-1}{-3}{binary/normal}{w_0}{011}{\kappa=0}
    \MakeNode{100}{1}{-3}{binary/normal}{w_0}{100}{\kappa=1}
    \MakeNode{101}{3}{-3}{binary/special}{w_0}{101}{\kappa=0}
    \MakeNode{110}{5}{-3}{binary/normal}{w_0}{110}{\kappa=1}
    \MakeNode{111}{7}{-3}{binary/special}{w_0}{111}{\kappa=0}

    \MakeNode{0000}{-7.5}{-4}{binary/normal}{w_0}{0000}{\kappa=4}
    \MakeNode{0001}{-6.5}{-4}{binary/special}{w_0}{0001}{\kappa=3}
    \MakeNode{0010}{-5.5}{-4}{binary/normal}{v_1}{0010}{\kappa=0}
    \MakeNode{0011}{-4.5}{-4}{binary/normal}{w_0}{0011}{\kappa=0}
    \MakeNode{0100}{-3.5}{-4}{binary/normal}{v_0}{0100}{\kappa=1}
    \MakeNode{0101}{-2.5}{-4}{binary/special}{v_0}{0101}{\kappa=0}
    \MakeNode{0110}{-1.5}{-4}{binary/normal}{w_0}{0110}{\kappa=1}
    \MakeNode{0111}{-0.5}{-4}{binary/special}{w_0}{0111}{\kappa=0}
    \MakeNode{1000}{0.5}{-4}{binary/normal}{w_0}{1000}{\kappa=2}
    \MakeNode{1001}{1.5}{-4}{binary/special}{w_0}{1001}{\kappa=1}
    \MakeNode{1010}{2.5}{-4}{binary/normal}{w_0}{1010}{\kappa=0}
    \MakeNode{1011}{3.5}{-4}{binary/normal}{w_0}{1011}{\kappa=0}
    \MakeNode{1100}{4.5}{-4}{binary/normal}{w_0}{1100}{\kappa=2}
    \MakeNode{1101}{5.5}{-4}{binary/special}{w_0}{1101}{\kappa=1}
    \MakeNode{1110}{6.5}{-4}{binary/normal}{w_0}{1110}{\kappa=0}
    \MakeNode{1111}{7.5}{-4}{binary/normal}{w_0}{1111}{\kappa=0}

    \begin{scope}[on background layer]
      \draw[binary/branch] (n-eps) -- (n-0);
      \draw[binary/branch] (n-eps) -- (n-1);
      \foreach \p in {0,1,00,01,10,11,000,001,010,011,100,101,110,111}{
      \draw[binary/branch] (n-\p) -- (n-\p0);
      \draw[binary/branch] (n-\p) -- (n-\p1);
      }
    \end{scope}
  \end{tikzpicture}
  \caption{The example of the assignment of $g$ for the frame $F'$.}
  \label{fig:map_g_example}
\end{figure}
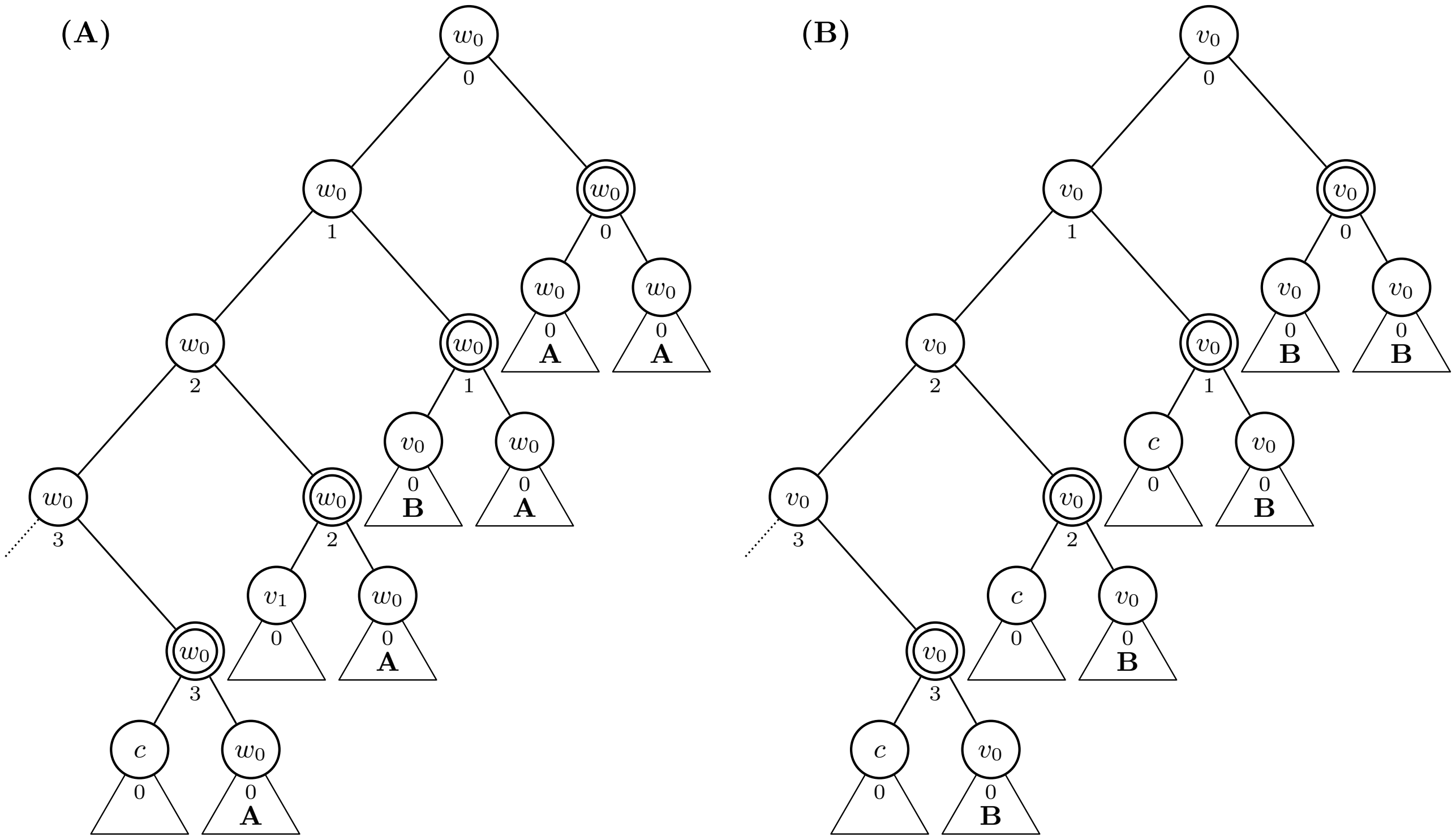
\begin{figure}[H]
  \centering
  \begin{tikzpicture}[binary/size=19pt, font=\small,
    counter/.style={font=\scriptsize,inner sep=.6pt,below=1.2pt},
    subtree/.style={line width=.45pt,line join=round}]
    \newcommand{\TreePoint}[5][]{%
      \node[binary/node,fill=white,#1] (#2) at (#3) {$#4$};
      \node[counter] at (#2.south) {$#5$};
    }
    \newcommand{\Subtree}[4]{%
      \TreePoint{#1}{#2}{#3}{0}
      \begin{scope}[on background layer]
        \draw[subtree] (#1.center) -- ++(-120:1.14cm) -- ++(1.14cm,0) -- cycle;
      \end{scope}
      \node[font=\small\bfseries,inner sep=0pt,yshift=-.77cm] at (#1.center) {#4};
    }
    \foreach \panel/\offset/\world/\firstvalue/\secondvalue/\thirdvalue/\repeatpanel in {
      A/0/w_0/v_0/v_1/c/B, B/8.65/v_0/c/c/c/}{
      \begin{scope}[xshift=\offset cm,name prefix=\panel-,x=1.6cm,y=1.8cm]
        \node[font=\bfseries] at (.2,0) {(\panel)};
        \TreePoint{root}{3,0}{\world}{0}
        \TreePoint{0}{2,-1}{\world}{1}
        \TreePoint{00}{1,-2}{\world}{2}
        \TreePoint{000}{0,-3}{\world}{3}
        \TreePoint[binary/special]{1}{4,-1}{\world}{0}
        \TreePoint[binary/special]{01}{3,-2}{\world}{1}
        \TreePoint[binary/special]{001}{2,-3}{\world}{2}
        \TreePoint[binary/special]{0001}{1,-4}{\world}{3}

        \foreach \fork/\valueleft/\panelleft in {
          1/\world/\panel,01/\firstvalue/\repeatpanel,001/\secondvalue/,0001/\thirdvalue/}{
          \Subtree{\fork0}{[xshift=-.65cm,yshift=-1.15cm]\fork.center}{\valueleft}{\panelleft}
          \Subtree{\fork1}{[xshift= .65cm,yshift=-1.15cm]\fork.center}{\world}{\panel}
        }

        \begin{scope}[on background layer]
          \draw[binary/branch] (0) -- (root) -- (1);
          \foreach \parent in {0,00,1,01,001,0001}
            \draw[binary/branch] (\parent0) -- (\parent) -- (\parent1);
          \draw[binary/branch] (000) -- (0001);
          \draw[binary/branch,densely dotted] (000) -- (-.4,-3.4);
        \end{scope}
      \end{scope}
    }
  \end{tikzpicture}
  \caption{The subtrees at $\varepsilon$ (A) and $010$ (B). Numbers below nodes give the counter values.
  Double circles mark the special nodes $1$, $01$, $001$ and $0001$ relative to each root.
  Each triangle marked A or B repeats that panel from its top node. In each unmarked triangle, $g$ is constant.}
  \label{fig:map_g_subtrees}
\end{figure}
This assignment of $g$ is like an automaton in a sense.
It reads a word (i.e. a bit sequence) $x\in B$ while dividing $x$ into word blocks of $0^n10$ or $0^m11$ where $m,n\in\mathbb{N}$.
If a $0^n10$ block is read, the process updates the assigned point to $\theta_w(n)$; if a $0^m11$ block is read, it remains in a waiting state.
After each block is read, the process returns to a normal node and the counter is reset.

For any $x\in B$, if $x$ is a normal node, then let $\sigma(x):=x11$.
And if $x$ is a special node, then let $\sigma(x):=x1$.
\begin{lemma}\label{lem:le-tree-map}
  The map $g:\mathcal{B}\to F'$ in Definition~\ref{def:le-assignment} is a surjective $p$-morphism.
\end{lemma}
\begin{proof}
  First, we check the Forth condition of $g$.
  Suppose that $x,y\in\mathcal{B}$ and $x\preceq y$.
  For any bit $i\in\{0,1\}$, $g(x)R'g(xi)$ holds by the definition of $g$.
  Since $\mathcal{B}$ is the binary tree, $x\preceq xi_1\preceq xi_1i_2\preceq\cdots\preceq y$ holds for some finite sequence of bits $i_1,i_2,\ldots$.
  Thus, by iterating this, $g(x)R' g(y)$ holds due to the transitivity and reflexivity of $R'$.

  Next, we check the Back condition of $g$.
  Fix $x\in\mathcal{B}$, and let $w:=g(x)\in W'$.
  Fix $v\in W'$ and suppose that $wR'v$.
  Since $\theta_w$ is a surjective map to $R'(w)$, there exists a natural number $n$ such that $\theta_w(n)=v$.

  By the definition of $\sigma(x)$, the node $\sigma(x)$ is always a normal node, and its counter is reset to $0$.
  In addition, $g(\sigma(x))=g(x)$ holds by the definition of $g$.
  Take $y:=\sigma(x)0^n10$.
  Then, $x\preceq y$ and $g(y)=\theta_w(n)=v$ hold.
  Thus, we obtain the Back condition of $g$.

  Finally, we have the surjectivity of $g$ since $g(0^n10)=\theta_{w_0}(n)$ holds for any $n\in\mathbb{N}$.
\end{proof}

\begin{proposition}\label{prop:terminal-extension}
  The extended map $g:\mathcal{B}^+\to F$ is a surjective $p$-morphism.
\end{proposition}
\begin{proof}
  By extending the domain of $g$ in Lemma~\ref{lem:le-tree-map} to $\mathcal{B}^+$, we can define a surjective $p$-morphism $g:\mathcal{B}^+\to F$ due to Lemma~\ref{lem:terminal-extension-general}.
\end{proof}
\begin{proposition}\label{prop:le-geometric-realization}
  For any at most countable rooted reflexive transitive frame $F=(W,R)$ with a non-empty final cluster, there exists a surjective $p$-morphism $f:\mathcal{C}_\leq \to F$.
\end{proposition}
\begin{proof}
  There exists a surjective $p$-morphism $h:\mathcal{C}_\leq \to\mathcal{B}^+$ by Proposition~\ref{prop:le-cone-map}.

  Let $C$ be the final cluster of $F$. If $W\setminus C\neq\emptyset$, then $F=F'+C$ for the rooted reflexive transitive subframe $F'$ on $W\setminus C$, so Proposition~\ref{prop:terminal-extension} gives a surjective $p$-morphism $g:\mathcal{B}^+\to F$. If $W=C$, we have a surjective $p$-morphism $g:\mathcal{B}^+\to F$ directly by mapping $B$ to a fixed point $c\in C$ and $\mathbb{Z}$ surjectively onto $C$.

  Therefore, the composition map $f:=g\circ h:\mathcal{C}_\leq\to F$ is a surjective $p$-morphism by Lemma~\ref{lem:p-morphism-composition}.
\end{proof}

\subsection{A countable submodel and strong completeness}
In this subsection, we introduce a method of extracting a final cluster from a transitive canonical model of a normal modal logic $\Lambda$ extending $D4.2$, and filtering the canonical frame of $\Lambda$ to an at most countable frame.
If $\Lambda=S4.2$, it is known that $\Lambda$ is strongly complete for the class of reflexive transitive frames with a non-empty final cluster by [\citen{tiomkinkaminski2007}, Proposition 3.9]. 
However, considering the later Subsection 4.4, we show more generally that every cone in the canonical model of $\Lambda$ ($\Lambda\supseteq D4.2$) has a non-empty final cluster without using this fact.

Let $\Gamma$ be a $\Lambda$-consistent set.
By Lindenbaum's Lemma and Lemma~\ref{lem:truth}, there exists a maximal $\Lambda$-consistent set $\Gamma^+$ such that $\Gamma\subseteq\Gamma^+$ and $M^\Lambda,\Gamma^+\models\Gamma$ in the transitive and confluent canonical model $M^\Lambda$ of $\Lambda$.
We can regard $\Gamma^+$ as a root of a generated submodel of the canonical model $M^\Lambda$ and continue to denote it by $M^\Lambda=(W^\Lambda,R^\Lambda,V^\Lambda)$ due to Lemma~\ref{lem:generated-truth}.
Of course, the frame properties of $F^\Lambda=(W^\Lambda,R^\Lambda)$ (e.g. reflexivity, transitivity, confluence, seriality, 2-density) are preserved in the generated subframe.
\begin{definition}\label{def:canonical-terminal-theory}
  Let $\Omega:=\bigcup_{x\in W^\Lambda}\{\varphi\mid\Box\varphi\in x\}$.
\end{definition}
\begin{lemma}\label{lem:canonical-terminal-consistent}
  The set of formulae $\Omega$ is $\Lambda$-consistent.
\end{lemma}
\begin{proof}
  Let $\Delta$ be a finite subset of $\Omega$.
  If $\Delta=\emptyset$, then $\Delta$ is $\Lambda$-consistent obviously.

  Let $x_i^\Box:=\{\varphi\mid\Box\varphi\in x_i\}$.
  We can take worlds $x_1,\ldots,x_k$ in $W^\Lambda$ such that $\Delta\subseteq x_1^\Box\cup\cdots\cup x_k^\Box$ by the definition of $\Omega$.
  Since the canonical frame $F^\Lambda=(W^\Lambda,R^\Lambda)$ is directed due to Lemma~\ref{lem:cone-directed} and Lemma~\ref{lem:canonical-properties}, there exists a world $z\in W^\Lambda$ such that $x_iR^\Lambda z$ for any $i\in\{1,\ldots,k\}$.
  Then, since $x_i^\Box\subseteq z$ holds for any $i\in\{1,\ldots,k\}$ by the definition of $R^\Lambda$, we have $\Delta\subseteq z$.

  Suppose that $\bigwedge \Delta\to\bot\in\Lambda$, i.e. $\vdash_{\Lambda}\neg\bigwedge\Delta$.
  Since $\Lambda\subseteq z$ holds due to the maximal $\Lambda$-consistency of $z$, we have $\neg\bigwedge\Delta\in z$.
  However, since $\Delta\subseteq z$ and $z$ is a maximal $\Lambda$-consistent set, we have $\bigwedge\Delta\in z$ inductively due to the conjunction property of a maximal $\Lambda$-consistent set, i.e. $\varphi\in z$ and $\psi\in z$ if and only if $\varphi\land\psi\in z$.
  This contradicts the $\Lambda$-consistency of $z$.
  Thus, $\Omega$ is $\Lambda$-consistent since $\bigwedge\Delta\to\bot\not\in\Lambda$.
\end{proof}

Due to this Lemma and Lindenbaum's Lemma, we can extend $\Omega$ into a maximal $\Lambda$-consistent set $\Omega^+$ such that $\Omega\subseteq\Omega^+$.

Note that $xR^\Lambda\Omega^+$ holds for any $x\in W^\Lambda$ since $x^\Box\subseteq\Omega\subseteq\Omega^+$.
In particular, if we take $x=\Gamma^+$, then $\Omega^+\in W^\Lambda$ holds, i.e. $\Omega^+$ belongs to the cone of $\Gamma^+$.

Thus, the canonical model $M^\Lambda$ has a non-empty final cluster.

\begin{definition}\label{def:le-countable-model}
  We define a non-empty subset $W'\subseteq W^\Lambda$ and an at most countable submodel $M':=M^\Lambda\restriction_{W'}$ of $M^\Lambda$ for $W'$ by induction as follows:
  \begin{enumerate}[(1)]
    \item Let $W_0:=\{\Gamma^+,\Omega^+\}$.
    \item For any $x\in W_k$ and any formula $\Diamond\psi$ such that $M^\Lambda,x\models\Diamond\psi$, we can choose a point $y_{x,\psi}\in W^\Lambda$ such that $xR^\Lambda y_{x,\psi}$ and $M^\Lambda,y_{x,\psi}\models\psi$.
    Then, a set of worlds $W_{k+1}$ is defined as follows: $$W_{k+1}:=W_k\cup\{y_{x,\psi}\mid x\in W_k, \ M^\Lambda,x\models\Diamond\psi\}.$$
    \item Let $W':=\bigcup_{k=0}^\infty W_k$.
  \end{enumerate}
\end{definition}
\begin{lemma}\label{lem:le-filter-at-most-countable}
  $$M',\Gamma^+\models\Gamma\iff M^\Lambda,\Gamma^+\models\Gamma$$
\end{lemma}
\begin{proof}
  By Lemma~\ref{lem:selective-truth} and choosing $x=\Gamma^+$, we have $M',\Gamma^+\models\Gamma\iff M^\Lambda,\Gamma^+\models\Gamma$.
\end{proof}
Note that $M'$ has a non-empty final cluster since $\Omega^+\in W'$.
Also, $M'$ is an at most countable, rooted, transitive model with a non-empty final cluster.
In particular, let $\Lambda:=S4.2$.
We have the following proposition.
\begin{proposition}\label{prop:le-countable-model}
  Suppose that $\Gamma$ is a $\Lambda$-consistent set of formulae and let $\Lambda=S4.2$.
  Then, there exists an at most countable rooted reflexive transitive frame $F=(W,R)$ with a non-empty final cluster such that $\Gamma$ is satisfiable at the root of $F$.
\end{proposition}
\begin{proof}
  For a canonical model $M^\Lambda$ of $\Lambda$, we can construct the submodel $M'$ by Definition~\ref{def:le-countable-model}.
  Since $M^\Lambda,\Gamma^+\models\Gamma$, it follows that $M',\Gamma^+\models\Gamma$ due to Lemma~\ref{lem:le-filter-at-most-countable}.
\end{proof}
\begin{theorem}\label{thm:le-strong-completeness}
  For every $n\geq2$, $\Lambda=S4.2$ has strong completeness for the frame $F_n=(\mathbb{R}^n,\leq)$.
\end{theorem}
\begin{proof}
  It suffices to show that $\Gamma\models_{F_n}\varphi$ implies $\Gamma\vdash_\Lambda\varphi$ for any set of formulae $\Gamma\cup\{\varphi\}$.
  By Proposition~\ref{prop:completeness-satisfiable}, it suffices to show that $\Gamma$ is satisfiable on $F_n$ whenever $\Gamma$ is a $\Lambda$-consistent set.
  By Corollary~\ref{cor:Fn_to_F2_p-mor} and Lemma~\ref{lem:pull-back}, it suffices to show that $\Gamma$ is satisfiable on $F_2$ whenever $\Gamma$ is a $\Lambda$-consistent set.

  By Proposition~\ref{prop:le-countable-model}, $\Gamma$ is satisfiable at the root of an at most countable rooted reflexive transitive frame $F$ with a non-empty final cluster.
  By Lemma~\ref{lem:pull-back} and Proposition~\ref{prop:le-geometric-realization}, $\Gamma$ is satisfiable on $\mathcal{C}_\leq$.
  Since $\mathcal{C}_\leq$ is a cone in $F_2$, $\Gamma$ is satisfiable on $F_2$ by Lemma~\ref{lem:generated-truth}.
\end{proof}

\section{\texorpdfstring{Strong completeness of $OI.2$ with respect to $(\mathbb{R}^n,<)$}{Strong completeness of OI.2 with respect to (ℝⁿ, <)}}
In this section, let $\Lambda:=OI.2$ and let $F_n:=(\mathbb{R}^n,<)$.
Also, let $\Gamma$ be a $\Lambda$-consistent set.

We can establish soundness by checking seriality, transitivity, confluence, and 2-density of $F_n$.
\begin{proposition}\label{prop:lt-soundness}
  The normal modal logic $\Lambda=OI.2$ is sound for the frame $F_n$.
\end{proposition}

\subsection{\texorpdfstring{A surjective $p$-morphism from a cone to $I_2^+$}{A surjective p-morphism from a cone to I2+}}
In this subsection, the subdivision of a triangle $\nabla^\varepsilon$ and various definitions established in Subsection 3.1 (e.g. $A^\sigma$, $B^\sigma$, $C^\sigma$, $\nabla^\sigma$, $S_m^\sigma$, $\tau_\sigma$, $K^\sigma$) continue to be used.
In addition, let $\nabla:=\{C^\varepsilon\}\cup(\nabla^\varepsilon\setminus K^\varepsilon)$.
\begin{definition}\label{def:lt-geometric-map}
  For any point $x\in \nabla$, a map $h:\nabla\to I_2$ is defined as follows:
  $$h(x):=\begin{cases}
    \tau_{\sigma_x} & (\text{if}\ x\in\nabla^{\sigma_x}\setminus K^{\sigma_x}),\\
    \tau_{\sigma_x}^- & (\text{if}\ x\in K^{\sigma_x}).
  \end{cases}$$
\end{definition}
Figure~\ref{fig:subdivision_lt} and Figure~\ref{fig:subdivision_lt_recursive} show the overall assignment and an assignment in a recursive step, respectively.
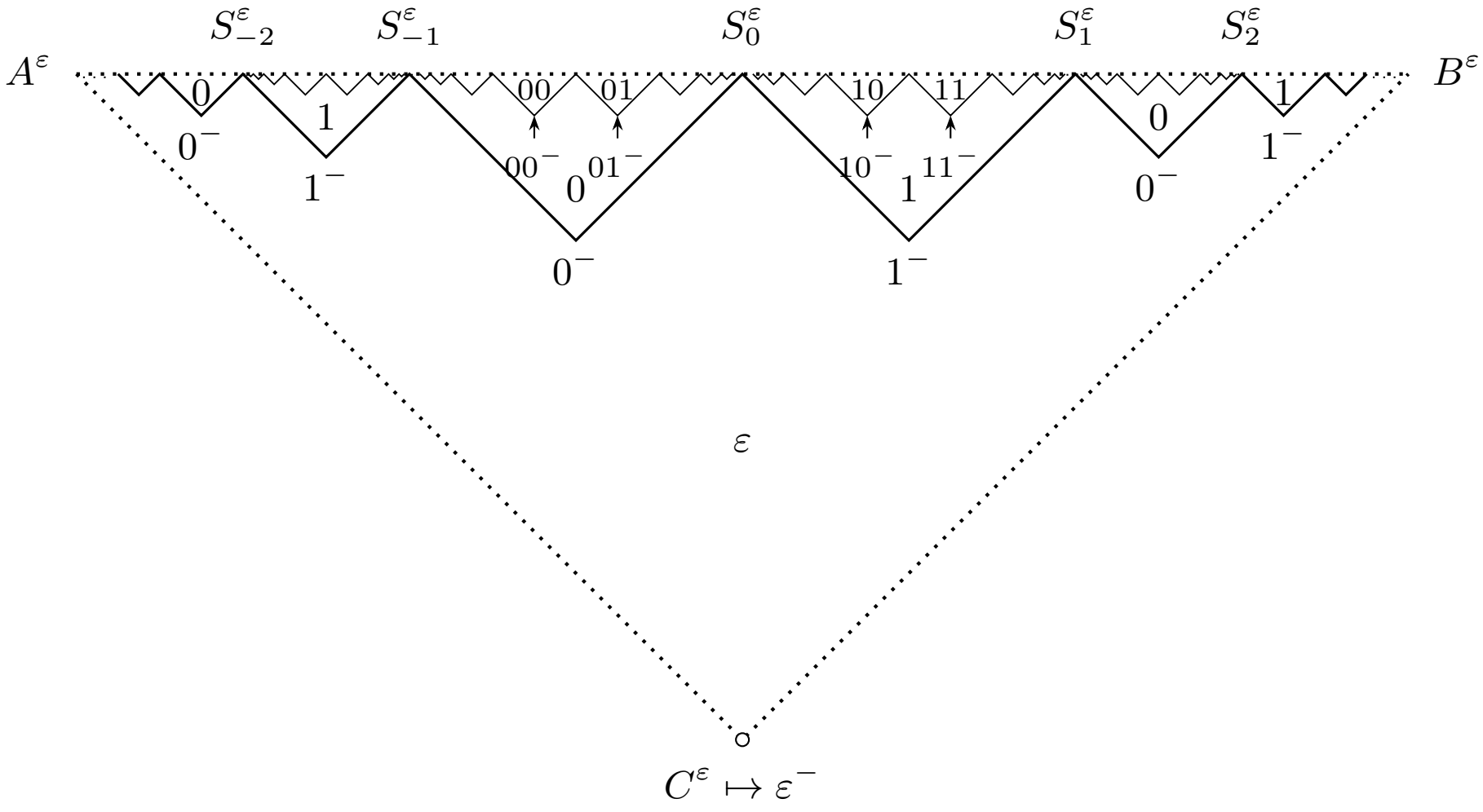
\begin{figure}[H]
  \centering
  \begin{tikzpicture}[x=0.9cm,y=0.9cm,
    every node/.style={font=\small,text height=1.6ex,text depth=0.4ex},
    tcvalue/.style={anchor=base,inner sep=1pt},
    tcboundary/.style={anchor=north,inner sep=1pt}]
    \begin{scope}[thick/.append style={dotted}]
      \tcSubdivision
    \end{scope}
    \node[left=2pt] at (-6,0) {$A^\varepsilon$};
    \node[right=2pt] at (6,0) {$B^\varepsilon$};
    \draw[fill=white] (0,-6) circle (1.5pt);
    \node[below=3pt] at (0,-6) {$C^\varepsilon\mapsto\varepsilon^-$};
    \foreach \m/\x in {-2/-4.5,-1/-3,0/0,1/3,2/4.5}
    \node[above=3pt] at (\x,0) {$S^\varepsilon_{\m}$};
    \node at (0,-3.3) {$\varepsilon$};
    \foreach \x/\y/\v/\lb/\rb in {
    1.5/-1.5/-1.15/0/1,3.75/-0.75/-0.50/1/0,4.875/-0.375/-0.28/0/1}{
    \foreach \s/\b in {-1/\lb,1/\rb}{
    \node[tcvalue] at ({\s*\x},\v) {$\b$};
    \node[tcboundary,yshift=-2pt] at ({\s*\x},\y) {$\b^-$};
    }
    }
    \foreach \x/\lb/\rb in {1.875/00/11,1.125/01/10}{
    \foreach \s/\b in {-1/\lb,1/\rb}{
    \node[tcvalue,font=\scriptsize] at ({\s*\x},-0.23) {$\b$};
    \draw[thin,-{Stealth[length=1.2mm,width=0.85mm]}]
    ({\s*\x},-0.58) -- ({\s*\x},-0.375);
    \node[tcboundary,font=\scriptsize] at ({\s*\x},-0.61) {$\b^-$};
    }
    }
  \end{tikzpicture}
  \caption{The subdivision of $\nabla^\varepsilon$ and the assignment $h:\nabla\to I_2$.
  Labels inside a triangle give the black-node assignment on the part outside its children and sloping sides; the points of its two sloping sides in $\nabla$ are assigned to the corresponding white node.
  The dotted top side and outer sloping sides are excluded, except for $C^\varepsilon$, which is assigned to $\varepsilon^-$.
  Only some stages and values are shown.}
  \label{fig:subdivision_lt}
\end{figure}
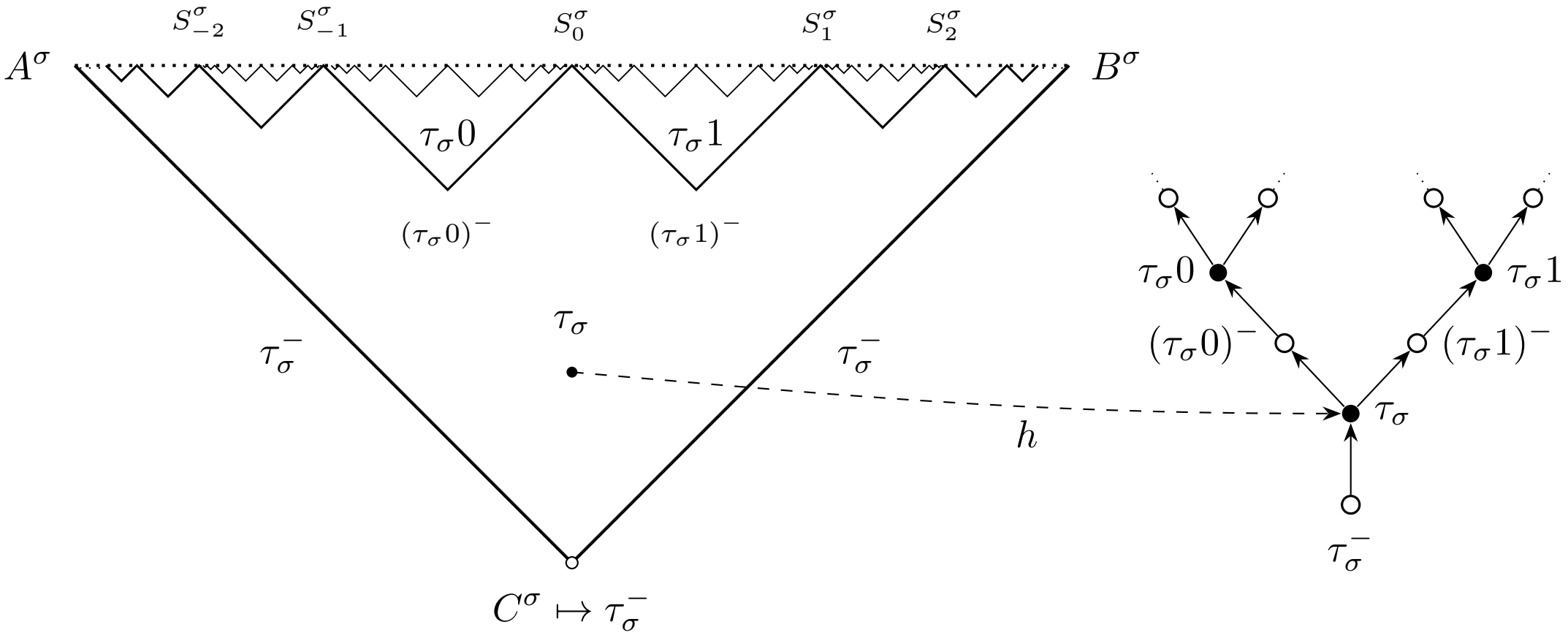
\begin{figure}[H]
  \centering
  \begin{tikzpicture}[x=0.75cm,y=0.75cm,>=Stealth,
    every node/.style={font=\normalsize},
    tcnode/.style={circle,fill=black,inner sep=1.6pt},
    tcwnode/.style={circle,draw=black,fill=white,semithick,inner sep=1.6pt}]
    \tcSubdivision
    \node[left=2pt] at (-6,0) {$A^\sigma$};
    \node[right=2pt] at (6,0) {$B^\sigma$};
    \draw[fill=white] (0,-6) circle (1.5pt);
    \node[below=3pt] at (0,-6) {$C^\sigma\mapsto\tau_\sigma^-$};
    \foreach \m/\x in {-2/-4.5,-1/-3,0/0,1/3,2/4.5}
    \node[above=3pt,font=\scriptsize] at (\x,0) {$S^\sigma_{\m}$};
    \node at (0,-3.1) {$\tau_\sigma$};
    \node[below left=1pt] at (-3,-3) {$\tau_\sigma^-$};
    \node[below right=1pt] at (3,-3) {$\tau_\sigma^-$};
    \foreach \x/\b in {-1.5/0,1.5/1}{
    \node at (\x,-0.85) {$\tau_\sigma\b$};
    \node[below=3pt,font=\scriptsize] at (\x,-1.5)
    {$(\tau_\sigma\b)^-$};
    }
    \node[tcwnode,label=below:{$\tau_\sigma^-$}]
    (tcwhite) at (9.4,-5.3) {};
    \node[tcnode,label=right:{$\tau_\sigma$}]
    (tcroot) at (9.4,-4.2) {};
    \node[tcwnode,label=left:{$(\tau_\sigma0)^-$}]
    (tcwleft) at (8.6,-3.35) {};
    \node[tcwnode,label=right:{$(\tau_\sigma1)^-$}]
    (tcwright) at (10.2,-3.35) {};
    \node[tcnode,label=left:{$\tau_\sigma0$}]
    (tcleft) at (7.8,-2.5) {};
    \node[tcnode,label=right:{$\tau_\sigma1$}]
    (tcright) at (11,-2.5) {};
    \draw[->] (tcwhite) -- (tcroot);
    \draw[->] (tcroot) -- (tcwleft);
    \draw[->] (tcwleft) -- (tcleft);
    \draw[->] (tcroot) -- (tcwright);
    \draw[->] (tcwright) -- (tcright);
    \foreach \p/\x in {tcleft/7.8,tcright/11}{
    \node[tcwnode] (tcnextleft) at ({\x-0.6},-1.6) {};
    \node[tcwnode] (tcnextright) at ({\x+0.6},-1.6) {};
    \draw[->] (\p) -- (tcnextleft);
    \draw[->] (\p) -- (tcnextright);
    \draw[dotted] (tcnextleft) -- ({\x-0.8},-1.3);
    \draw[dotted] (tcnextright) -- ({\x+0.8},-1.3);
    }
    \fill (0,-3.7) circle (1.4pt);
    \draw[->,dashed] (0,-3.7) to[out=-5,in=180]
    node[pos=0.6,below] {$h$} (tcroot.west);
  \end{tikzpicture}
  \caption{The recursive step inside $\nabla^\sigma$ and the corresponding subtree of $I_2$.
  The part outside its children and $K^\sigma$ is assigned to the black node $\tau_\sigma$, while $K^\sigma\cap\nabla$ is assigned to the white node $(\tau_\sigma)^-$.
  In particular, $K^\varepsilon\cap\nabla=\{C^\varepsilon\}$ (Figure~\ref{fig:subdivision_lt}).
  For example, the two central children are indexed by $(\sigma,0)$ and $(\sigma,1)$; their interiors outside their own children are assigned to $\tau_\sigma0$ and $\tau_\sigma1$, and their sloping sides to $(\tau_\sigma0)^-$ and $(\tau_\sigma1)^-$, respectively.}
  \label{fig:subdivision_lt_recursive}
\end{figure}

\begin{lemma}\label{lem:lt-triangle-map}
  The map $h:(\nabla,<)\to I_2$ defined in Definition~\ref{def:lt-geometric-map} is a surjective $p$-morphism.
\end{lemma}
\begin{proof}
  In our notation, the map in [\citen{shapirovskyShehtman2003}, Lemma 15] sends $C^\varepsilon$ to the reflexive node $\varepsilon$ and agrees with $h$ elsewhere.
  By Back at $C^\varepsilon$ for that map, the strict successors of $C^\varepsilon$ in $\nabla$ map onto the entire original tree, including $\varepsilon$.
  This is precisely the successor set of the new white root $h(C^\varepsilon)=\varepsilon^-$, so Forth and Back hold at $C^\varepsilon$.
  At every other point the successor images are unchanged, since $C^\varepsilon$ has no predecessor in $\nabla$.
  Thus, $h$ is a surjective $p$-morphism.
\end{proof}
Let $\mathcal{C}_<:=\mathrm{Cone}_<(C^\varepsilon)=\{x\in\mathbb{R}^2\mid C^\varepsilon<x\}\cup\{C^\varepsilon\}$ be a \emph{$<$-Cone} with apex $C^\varepsilon$.
Its part below the $x$-axis is $\nabla$.
We extend the domain of $h$ to $\mathcal{C}_<$, using the same symbol.
Let $x=(x_1,x_2)\in\mathcal{C}_<\setminus\nabla$ and $h(x):=\lfloor x_1\rfloor$, where $\lfloor x_1\rfloor$ is regarded as a point of the final cluster $\mathbb{Z}$ of $I_2^+$.
\begin{proposition}\label{prop:lt-cone-map}
  The extended map $h:(\mathcal{C}_<,<)\to I_2^+$ is a surjective $p$-morphism.
\end{proposition}
\begin{proof}
  As in [\citen{shapirovskyShehtman2003}, the proof of Theorem 16], Lemma~\ref{lem:lt-triangle-map} gives Forth and Back below the $x$-axis.
  The remaining cases follow as in Proposition~\ref{prop:le-cone-map}: for $x=(x_1,x_2)$ and $k\in\mathbb{Z}$, take $y=(k,T)$ with $T>\max\{0,x_2+|k-x_1|\}$, so that $x<y$ and $h(y)=k$.
\end{proof}

\subsection{\texorpdfstring{A necessary condition for being a $p$-morphic image of $I_2^+$}{A necessary condition for being a p-morphic image of I2+}}
We introduce a frame property that is necessary for the existence of a surjective $p$-morphism $g:I_2^+\to F$.
\begin{definition}\label{def:star}
  We define a \emph{reflexive substitute property} $(\mathsf{RSP})$ of a frame $F=(W,R)$ as follows:
  $$
  \forall x\in W\ \exists b\in R(x)\ R(x)=R(b).
  $$
\end{definition}
\begin{definition}\label{def:rho}
  Fix a frame $F=(W,R)$ that satisfies $\mathsf{RSP}$.
  For each $x\in W$, choose a reflexive point $b$ such that $xRb$ and $R(x)=R(b)$, and let $\mathrm{ref}(x):=b$.
  In particular, let $\mathrm{ref}(x):=x$ when $x$ is reflexive.
\end{definition}
Note that $\mathsf{RSP}$ implies that $b$ is a reflexive point since $b\in R(x)=R(b)$ holds.
In addition, if $x$ is reflexive, the requirement in $\mathsf{RSP}$ for $x$ is satisfied by taking $b=x$.
Moreover, different choices of $\mathrm{ref}(x)$ are mutually $R$-related.

We can understand the origin of $\mathsf{RSP}$ as follows:
\begin{enumerate}[(1)]
  \item Suppose that there exists a surjective $p$-morphism $g:I_2^+\to F$ and fix $x\in F$.
  \item There exists a node $u\in I_2^+$ such that $g(u)=x$.
  \item If $u$ is a black node or belongs to the final cluster, then $x$ is reflexive, so we can take $b=x$.
  \item If $u$ is a white node, take the black node $v\in I_2$ such that $u=v^-$.
  Let $g(u):=x$ and $g(v):=b$.
  Since $u\preceq v$, we have $xRb$ by the Forth condition of $g$.
  \item By Lemma~\ref{lem:p-morphism-image}, $R(g(w))=g(\preceq(w))$ holds for any $w\in I_2^+$.
  \item We have the two equations as follows:
  $$\begin{cases}
    R(x)=R(g(u))=g(\preceq(u)),\\
    R(b)=R(g(v))=g(\preceq(v)).
  \end{cases}$$
  \item Then, $\preceq(u)=\preceq(v)$ holds due to Lemma~\ref{lem:white-black-futures}, so we obtain $R(x)=R(b)$.
\end{enumerate}

\begin{proposition}
  $\mathsf{RSP}$ implies seriality and 2-density for any frame $F=(W,R)$.
\end{proposition}
\begin{proof}
  For any $x\in W$, there exists a point $b$ such that $xRb$ by $\mathsf{RSP}$, so it follows that $F$ is serial.

  For any $x,y,z\in W$ such that $xRy$ and $xRz$, there exists a reflexive point $b$ such that $xRb$ and $R(x)=R(b)$ by $\mathsf{RSP}$.
  It follows that $bRy$ and $bRz$ since $y,z\in R(x)=R(b)$.
  Thus, $F$ is 2-dense.
\end{proof}
Note that 2-density implies $\mathsf{RSP}$ in a finite serial transitive frame, since $R(x)$ is a finite set for any $x\in W$ and we can apply $m$-density for all points in $R(x)$.
However, 2-density (and $m$-density) does not imply $\mathsf{RSP}$ in an infinite frame $F$, even if $F$ is transitive, serial, and confluent.
Indeed, we can take $W=\{r,c\}\sqcup\mathbb{Q}$ and $$R=\{(r,r),(c,c),(r,c)\}\cup\{(r,q)\mid q\in\mathbb{Q}\}\cup\{(q,c)\mid q\in\mathbb{Q}\}\cup\{(p,q)\mid p,q\in\mathbb{Q}\ \text{and}\ p<q\}$$ as a counterexample, with a reflexive root $r$, a reflexive final point $c$, and the strict order relation $<$ on the set of rational numbers $\mathbb{Q}$.

On finite serial transitive frames, an equivalent condition is given in [\citen{shapirovskyShehtman2003}, Lemma 9] in terms of successor clusters.
Namely, $\mathsf{RSP}$ collapses into 2-density, while $\mathsf{RSP}$ is a stronger condition than that in general.
This exactly reflects the condition required for a frame $F$ to be a $p$-morphic image of $I_2^+$.
In other words, since the original paper [\citen{shapirovskyShehtman2003}] constructs the black-and-white binary tree specifically for finite target frames, $\mathsf{RSP}$ is not required independently.

In addition, if there exists a surjective $p$-morphism $g:I_2^+\to F$, then $g(\varepsilon^-)$ is a root of $F$.
Indeed, every node other than $\varepsilon^-$ is a successor of $\varepsilon^-$, so every point of $F$ other than $g(\varepsilon^-)$ is a successor of $g(\varepsilon^-)$ by surjectivity and Forth.
Similarly, if there exists a surjective $p$-morphism $g:I_2^+\to F$, then we show that $F$ has a non-empty final cluster as follows:
\begin{enumerate}[(1)]
  \item Fix $y\in F$ and $c\in C_\mathbb{Z}$.
  There exists a node $z$ such that $g(z)=y$ since $g$ is a surjection.
  \item Since $z\preceq c$, $yRg(c)$ holds due to the Forth condition of $g$.
  Thus, $g(c)$ is a reflexive final point.
\end{enumerate}
Therefore, a target frame $F$ should be transitive and at most countable, satisfy $\mathsf{RSP}$, have a root, and have a non-empty final cluster.

\subsection{\texorpdfstring{A surjective $p$-morphism from $I_2^+$ to an at most countable frame}{A surjective p-morphism from I2+ to an at most countable frame}}
We adjust the assignment in Definition~\ref{def:le-assignment} to the black-and-white binary tree $I_2$ by using the same idea.

\begin{figure}[H]
  \centering
  \vspace{-4mm}
  \begin{tikzpicture}[binary/size=30pt,
    binary/label/.append style={font=\small}]
    \node[binary/node,binary/white] (white-normal) at (-3.4,2.0) {$w$};
    \node[binary/node,binary/special,binary/white] (white-special) at (3.4,2.0) {$w$};
    \node[binary/node,binary/black] (normal) at (-3.4,0) {};
    \node[binary/node,binary/special,binary/black] (special) at (3.4,0) {};
    \foreach \p in {normal,special}{
      \node[fill=white,inner sep=0.7pt] at (\p.center) {$\bar w$};
      \node[binary/label,left=2pt of white-\p] {$x^-$};
      \node[binary/label,right=2pt of white-\p] {$\kappa=k$};
      \node[binary/label,left=2pt of \p] {$x$};
      \node[binary/label,right=2pt of \p] {$\kappa=k$};
    }
    \node[binary/node,binary/white] (normal0) at (-4.9,-2.2) {$\bar w$};
    \node[binary/node,binary/special,binary/white] (normal1) at (-1.9,-2.2) {$\bar w$};
    \node[binary/node,binary/white,minimum size=34pt] (special0) at (1.9,-2.2) {$\theta_{\bar w}(k)$};
    \node[binary/node,binary/white] (special1) at (4.9,-2.2) {$\bar w$};
    \foreach \p in {normal,special}{
      \node[binary/label,left=2pt of \p0] {$(x0)^-$};
      \node[binary/label,right=2pt of \p1] {$(x1)^-$};
    }
    \foreach \p/\countvalue in {normal0/k+1,normal1/k,special0/0,special1/0}{
      \node[binary/label,below=2pt of \p] {$\kappa=\countvalue$};
    }
    \begin{scope}[on background layer]
      \foreach \p in {normal,special}{
        \draw[binary/edge] (white-\p) -- (\p);
        \draw[binary/edge] (\p) -- node[binary/bit,pos=0.52] {$0$} (\p0);
        \draw[binary/edge] (\p) -- node[binary/bit,pos=0.52] {$1$} (\p1);
      }
    \end{scope}
  \end{tikzpicture}
  \caption{The assignment rule in Definition~\ref{def:lt-assignment} (2) and (3).
  In this figure, let $\bar w:=\mathrm{ref}(w)$.
  A circle node is normal, and a double circle node is special.
  Hatched nodes are black, and unshaded nodes are white.}
  \label{fig:map_g_assignment_rule_lt}
\end{figure}
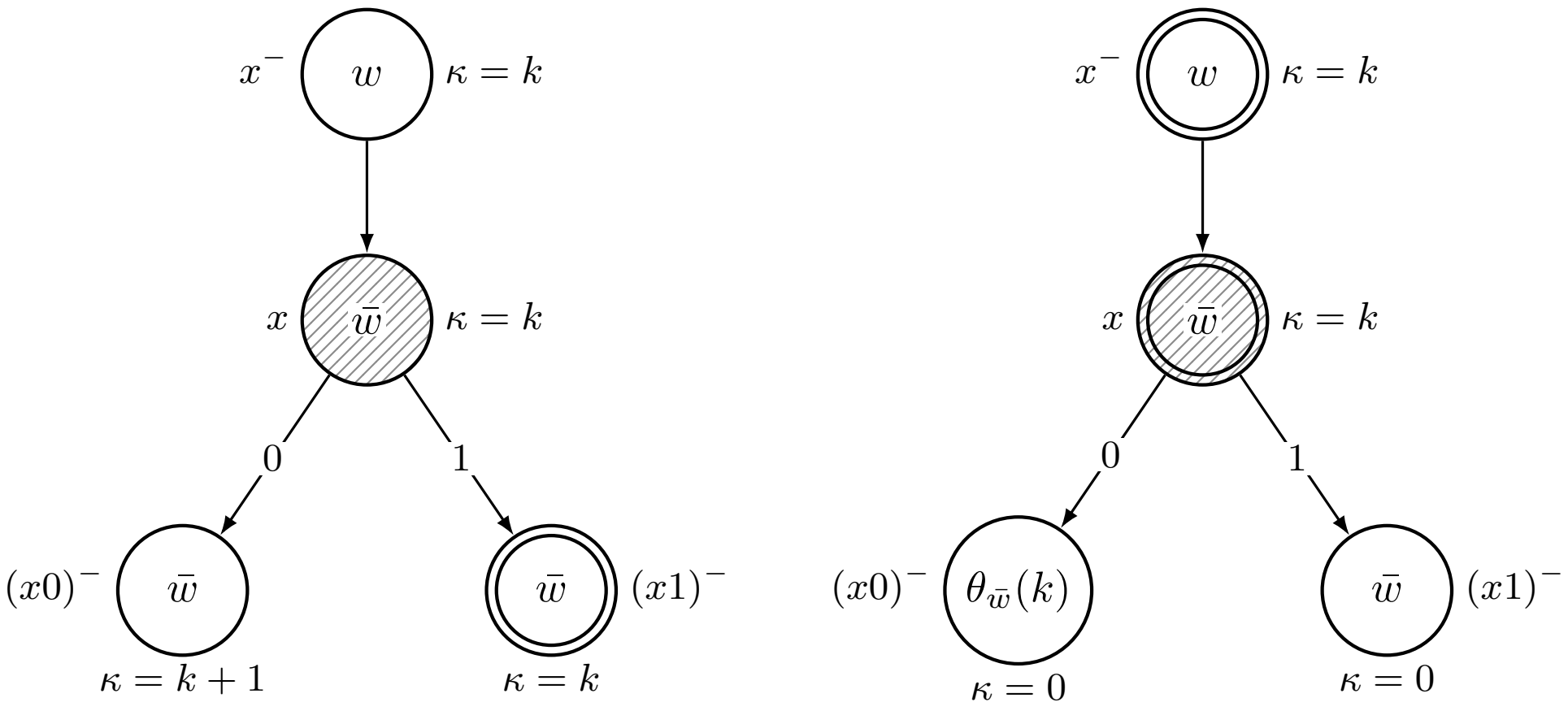

Let $F=(W,R)$ be a transitive and at most countable frame that satisfies $\mathsf{RSP}$, has a root $w_0$, and has a non-empty at most countable final cluster $C$.
For any reflexive point $w\in W$, we can take a numbering surjection $\theta_w:\mathbb{N}\to R(w)$, where $\mathbb{N}=\{0,1,2,\ldots\}$ is the set of all natural numbers.
\begin{definition}\label{def:lt-assignment}
  We define a map $g:I_2\to F$, a counter $\kappa:I_2\to\mathbb{N}$, and a normal/special node in $I_2$ by induction as follows:
  \begin{enumerate}[(1)]
    \item Let $g(\varepsilon^-):=w_0$ and $\kappa(\varepsilon^-)=0$.
    Let $\varepsilon^-$ be a normal (and white) node in $I_2$. Then (3) gives $g(\varepsilon)=\mathrm{ref}(w_0)$ and $\kappa(\varepsilon)=0$.
    \item Fix a black node $x\in I_2$.
    Suppose that $g(x)$ and $\kappa(x)$ are already defined as $g(x):=w$ and $\kappa(x):=k$, where $wRw$.
    \begin{enumerate}
      \item When $x$ is a normal node, let $g((x0)^-):=w$, $\kappa((x0)^-):=k+1$, $g((x1)^-):=w$, and $\kappa((x1)^-):=k$.
      In addition, let $(x0)^-$ be a normal (and white) node, and let $(x1)^-$ be a special (and white) node.
      \item When $x$ is a special node, let $g((x0)^-):=\theta_w(k)$, $\kappa((x0)^-):=0$, $g((x1)^-):=w$, and $\kappa((x1)^-):=0$.
      In addition, let $(x0)^-$ and $(x1)^-$ be normal (and white) nodes.
    \end{enumerate}
    \item Fix a white node $x^-\in I_2$.
    Suppose that $g(x^-)$ and $\kappa(x^-)$ are already defined as $g(x^-):=w$ and $\kappa(x^-):=k$.
    \begin{enumerate}
      \item When $x^-$ is a normal node, let $g(x):=\mathrm{ref}(w)$, $\kappa(x):=k$.
      Also, let $x$ be a normal (and black) node.
      \item When $x^-$ is a special node, let $g(x):=\mathrm{ref}(w)$, $\kappa(x):=k$.
      Also, let $x$ be a special (and black) node.
    \end{enumerate}
  \end{enumerate}
  These are shown in Figure~\ref{fig:map_g_assignment_rule_lt}.
\end{definition}

This assignment of $g$ is similar to the assignment in Definition~\ref{def:le-assignment}.
We can regard $g$ as an automaton too.
It reads a word $x\in B$ (or white node $x^-\in I_2$) while dividing $x$ into word blocks of $0^n10$ or $0^m11$, where $n$ and $m$ are natural numbers.
For the case (2) in Definition~\ref{def:lt-assignment}, if a $0^n10$ block is read, the process transitions to the next point; if a $0^m11$ block is read, it remains in a waiting state.
After each block is read, the process returns to a normal node and the counter is reset.
For the case (3) in Definition~\ref{def:lt-assignment}, whenever a transition occurs from a white node to a unique black node, the assignment changes from $w$ to the reflexive point $\mathrm{ref}(w)$, and then it reads the next bit in a block.

\begin{lemma}\label{lem:lt-tree-map}
  The map $g:I_2\to F$ in Definition~\ref{def:lt-assignment} is a surjective $p$-morphism.
\end{lemma}
\begin{proof}
  First, we can easily check the Forth condition of $g$ by using an argument similar to that in Lemma~\ref{lem:le-tree-map}.

  Next, we check the Back condition of $g$ in the same way as Lemma~\ref{lem:le-tree-map}.
  Fix $x\in I_2$, and let $w:=g(x)\in W$.
  Fix $v\in W$ and suppose that $wRv$.

  Suppose that $x$ is a black node.
  There exists a natural number $n$ such that $\theta_w(n)=v$ due to the surjection $\theta_w$.
  A node $\sigma(x)$ is defined as $\sigma(x):=x11$ if $x$ is a normal node, and $\sigma(x):=x1$ if $x$ is a special node.
  We can take $y:=(\sigma(x)0^n10)^-$ such that $x\preceq y$ and $g(y)=v$.

  If $x$ is a white node, let $z$ be the black node such that $x=z^-$.
  Then $g(z)=\mathrm{ref}(w)$ holds.
  It follows that $v\in R(w)=R(\mathrm{ref}(w))=R(g(z))$ due to Definition~\ref{def:rho}.

  By $g(z)Rv$ and the Back condition of the black node $z$, there exists a node $y$ such that $z\preceq y$ and $g(y)=v$.
  Since $x\preceq z$, $x\preceq y$ holds due to transitivity of $\preceq$.
  Thus, the Back condition of a white node holds.

  Finally, $g(\varepsilon^-)=w_0$, and every point in $R(w_0)$ has a preimage by Back at $\varepsilon^-$. Since $W=\{w_0\}\cup R(w_0)$, $g$ is surjective.
\end{proof}
\begin{proposition}\label{prop:lt-terminal-extension}
  There exists an extended surjective $p$-morphism $g:I_2^+\to F$.
\end{proposition}
\begin{proof}
  Let $C$ be a non-empty at most countable final cluster of $F$.
  We can take a surjection $\eta:\mathbb{Z}\to C$.

  The extended map $g:I_2^+\to F$ is defined as $g(m):=\eta(m)$ for any integer $m\in\mathbb{Z}$.
  In the final cluster $C$, due to Lemma~\ref{lem:p-morphism-image}, surjectivity of $\eta$ and $R(c)=C$ for any $c\in C$, we can show that the map $g$ is a $p$-morphism as follows:
  $$R(g(m))=R(\eta(m))=C=\eta(\mathbb{Z})=g(\mathbb{Z})=g(\preceq(m)).$$
  For any $x\in I_2$, we also have $g(\preceq_{I_2^+}(x))=g(\preceq_{I_2}(x))\cup g(\mathbb{Z})=R(g(x))\cup C=R(g(x))$.
  Thus, the map $g:I_2^+\to F$ is a $p$-morphism.
\end{proof}
\begin{proposition}\label{prop:lt-geometric-realization}
  For any transitive and at most countable frame $F=(W,R)$ with a non-empty final cluster that satisfies $\mathsf{RSP}$ and has a root $w_0$, there exists a surjective $p$-morphism $f:\mathcal{C}_<\to F$ with $f(C^\varepsilon)=w_0$.
\end{proposition}
\begin{proof}
  First, there exists a surjective $p$-morphism $h:\mathcal{C}_<\to I_2^+$ by Proposition~\ref{prop:lt-cone-map}.

  Secondly, there exists a surjective $p$-morphism $g:I_2^+\to F$ by Proposition~\ref{prop:lt-terminal-extension}, with $g(h(C^\varepsilon))=g(\varepsilon^-)=w_0$.

  Finally, the composition map $f:=g\circ h:\mathcal{C}_<\to F$ is a surjective $p$-morphism by Lemma~\ref{lem:p-morphism-composition}.
\end{proof}

\subsection{A countable submodel and strong completeness}
Let $\Lambda:=OI.2$.
Let $\Gamma$ be a $\Lambda$-consistent set.
In the same way as Subsection 3.3, $M^\Lambda,\Gamma^+\models\Gamma$ holds, for some maximal $\Lambda$-consistent set $\Gamma^+(\supseteq\Gamma)$.
We can regard $\Gamma^+$ as a root of a generated submodel of $M^\Lambda$ and continue to denote it by $M^\Lambda=(W^\Lambda,R^\Lambda,V^\Lambda)$ due to Lemma~\ref{lem:generated-truth}.
Then, transitivity, seriality, confluence, and 2-density of $F^\Lambda=(W^\Lambda,R^\Lambda)$ are preserved in the generated subframe.

We can show that the canonical model $M^\Lambda$ has reflexive substitutes.
\begin{definition}\label{def:sigma-x}
  For any $x\in W^\Lambda$, the set of formulae $\Sigma_x$ is defined as follows:
  $$
  \Sigma_x=\{\varphi\mid\Box\varphi\in x\}
  \cup\{\Diamond\varphi\mid\Diamond\varphi\in x\}.
  $$
\end{definition}
\begin{lemma}\label{lem:sigma-x-consistent}
  The set of formulae $\Sigma_x$ is $\Lambda$-consistent for any $x\in W^\Lambda$.
\end{lemma}
\begin{proof}
  Let $\Delta$ be a finite subset of $\Sigma_x$.
  If $\Delta=\emptyset$, then $\Delta$ is $\Lambda$-consistent obviously.
  It suffices to show that $\bigwedge\Delta\to\bot\not\in\Lambda$ holds when $\Delta\neq\emptyset$.

  Let $\Delta:=\{\varphi_1,\ldots,\varphi_k,\Diamond\psi_1,\ldots,\Diamond\psi_l\}$ for nonnegative integers $k$ and $l$ with $k+l>0$, and suppose that $\Box\varphi_i\in x$ and $\Diamond\psi_j\in x$ for any $i\in\{1,\ldots,k\}$ and $j\in\{1,\ldots,l\}$ since $\Delta\subseteq\Sigma_x$.
  We divide the problem into two cases: case (1) and case (2).
  \begin{enumerate}[(1)]
    \item Let $l=0$.
    Since $x$ is a maximal $\Lambda$-consistent set, we have $\bigwedge_{i=1}^k\Box\varphi_i\in x$ inductively due to the conjunction property of a maximal $\Lambda$-consistent set, i.e. $\rho\in x$ and $\pi\in x$ if and only if $\rho\land\pi\in x$ for any formulae $\rho$ and $\pi$.

    Since a formula $\Box\rho\land\Box\pi\to\Box(\rho\land\pi)$ is a theorem of every normal modal logic for all formulae $\rho$ and $\pi$, $\Box\bigwedge_{i=1}^k\varphi_i\in x$ holds.
    Let $\Phi:=\bigwedge_{i=1}^k\varphi_i$.
    Then, $M^\Lambda,x\models\Box\Phi$ holds by Lemma~\ref{lem:truth}.

    Since the canonical frame $F^\Lambda$ is serial and $\Lambda$ is a normal modal logic, we have $M^\Lambda,x\models\Box\Phi\to\Diamond\Phi$.
    Thus, we obtain $M^\Lambda,x\models\Diamond\Phi$.
    So, $\Diamond\Phi\in x$ holds by Lemma~\ref{lem:truth}.

    By Lemma~\ref{lem:diamond-consistent}, it follows that $\Phi$ is $\Lambda$-consistent.
    Therefore, $\bigwedge\Delta\to\bot\not\in\Lambda$ holds.
    \item Let $l\geq1$.
    In the same way as in case (1), $\Box\Phi\in x$ holds, where $\Phi:=\bigwedge_{i=1}^k\varphi_i$ (if $k=0$, then $\Phi=\top$ and $\Box\top\in x$ follows by Necessitation).
    Since $\Diamond\psi_j\in x$ for all $j$, we have $\bigwedge_{j=1}^l\Diamond\psi_j\in x$ (i.e. $M^\Lambda,x\models\bigwedge_{j=1}^l\Diamond\psi_j$) inductively due to the conjunction property of a maximal $\Lambda$-consistent set.
    Since $F^\Lambda$ is $l$-dense by Lemma~\ref{lem:canonical-properties} and Lemma~\ref{lem:ad-m}, we have $M^\Lambda,x\models\Diamond\psi_1\land\cdots\land\Diamond\psi_l\to\Diamond(\Diamond\psi_1\land\cdots\land\Diamond\psi_l)$.
    
    Thus, it follows that $M^\Lambda,x\models\Diamond\left(\bigwedge_{j=1}^l\Diamond\psi_j\right)$.
    So, we have $\Diamond\left(\bigwedge_{j=1}^l\Diamond\psi_j\right)\in x$ by Lemma~\ref{lem:truth}.

    Let $\Psi:=\bigwedge_{j=1}^l\Diamond\psi_j$.
    We show that $\Diamond(\Phi\land\Psi)\in x$ by contradiction.

    Suppose that $\Diamond(\Phi\land\Psi)\not\in x$.
    Then, we have $\neg\Diamond(\Phi\land\Psi)\in x$ by the property of the maximal $\Lambda$-consistent set $x\in W^\Lambda$, i.e. $\pi\not\in x$ implies $\neg\pi\in x$ for any formula $\pi$.
    It follows that $\Box\neg(\Phi\land\Psi)\in x$ by the duality between $\Box$ and $\Diamond$.
    Since $\neg(\Phi\land\Psi)$ and $\Phi\to\neg\Psi$ are equivalent, we have $\Box(\Phi\to\neg\Psi)\in x$.
    By the axiom $K$ and MP, we obtain $\Box\Phi\to\Box\neg\Psi\in x$.

    Since $\Box\Phi\in x$, we have $\Box\neg\Psi\in x$ due to MP.
    It follows that $\neg\Diamond\Psi\in x$ by the duality between $\Box$ and $\Diamond$.
    Since $x$ is a maximal $\Lambda$-consistent set, $\Diamond\Psi\not\in x$ holds.
    But this contradicts $\Diamond\Psi\in x$ as shown above.

    Thus, $\Diamond(\Phi\land\Psi)\in x$ holds.
    Due to Lemma~\ref{lem:diamond-consistent}, the formula $\Phi\land\Psi$ is $\Lambda$-consistent.
    Therefore, $(\Phi\land\Psi)\to\bot\not\in\Lambda$ holds, i.e. $\bigwedge\Delta\to\bot\not\in\Lambda$ is proved.
  \end{enumerate}
  Hence, $\Sigma_x$ is $\Lambda$-consistent for any $x\in W^\Lambda$.
\end{proof}
Due to this Lemma and Lindenbaum's Lemma, we can extend $\Sigma_x$ into a maximal $\Lambda$-consistent set $\Sigma_x^+$ such that $\Sigma_x\subseteq\Sigma_x^+$ for any point $x\in W^\Lambda$.
\begin{proposition}\label{prop:canonical-star}
  For any point $x\in W^\Lambda$, the following holds:
  \begin{enumerate}[(1)]
    \item $xR^\Lambda\Sigma_x^+$ and $\Sigma_x^+\in W^\Lambda$,
    \item $R^\Lambda(x)=R^\Lambda(\Sigma_x^+)$,
    \item $\Sigma_x^+R^\Lambda\Sigma_x^+$.
  \end{enumerate}
  Thus, the canonical frame $F^\Lambda$ satisfies $\mathsf{RSP}$.
\end{proposition}
\begin{proof}
  \begin{enumerate}[(1)]
    \item By the definition of canonical frame, $xR^\Lambda\Sigma_x^+$ if and only if $\{\varphi\mid\Box\varphi\in x\}\subseteq\Sigma_x^+$.
    Now, $\{\varphi\mid\Box\varphi\in x\}\subseteq\Sigma_x\subseteq\Sigma_x^+$ holds due to Definition~\ref{def:sigma-x} and Lindenbaum's Lemma.
    Thus, we have $xR^\Lambda\Sigma_x^+$.
    Since $x\in W^\Lambda$ and $M^\Lambda$ is a generated submodel, we also have $\Sigma_x^+\in W^\Lambda$.
    \item For any $y\in R^\Lambda(\Sigma_x^+)$, we have $xR^\Lambda\Sigma_x^+R^\Lambda y$ due to the conclusion of (1).
    So we obtain $R^\Lambda(\Sigma_x^+)\subseteq R^\Lambda(x)$ since $R^\Lambda$ is transitive.

    We show $R^\Lambda(x)\subseteq R^\Lambda(\Sigma_x^+)$.
    Fix $y\in R^\Lambda(x)$.
    By Lemma~\ref{lem:canonical-relation}, $\Sigma_x^+R^\Lambda y$ if and only if $\{\Diamond\varphi\mid\varphi\in y\}\subseteq\Sigma_x^+$.

    Thus, it suffices to show that $\Diamond\varphi\in\Sigma_x^+$ for any formula $\varphi\in y$.
    By Lemma~\ref{lem:canonical-relation}, $\{\Diamond\varphi\mid\varphi\in y\}\subseteq x$ holds since $xR^\Lambda y$.
    Hence, we have $\Diamond\varphi\in x$.
    By Definition~\ref{def:sigma-x}, we obtain $\Diamond\varphi\in\{\Diamond\varphi\mid\Diamond\varphi\in x\}\subseteq\Sigma_x\subseteq\Sigma_x^+$.
    Therefore, it follows that $R^\Lambda(x)\subseteq R^\Lambda(\Sigma_x^+)$.
    \item We have $\Sigma_x^+\in R^\Lambda(x)=R^\Lambda(\Sigma_x^+)$ due to the conclusions of (1) and (2).
  \end{enumerate}
  Thus, by Definition~\ref{def:star}, $F^\Lambda$ satisfies $\mathsf{RSP}$.
\end{proof}

In the same way as Definition~\ref{def:canonical-terminal-theory} and Lemma~\ref{lem:canonical-terminal-consistent}, we take a final point $\Omega^+$ of $M^\Lambda$.
Note that this cone is directed due to Lemma~\ref{lem:cone-directed} even when the canonical model is not reflexive.

To preserve $\mathsf{RSP}$ even when $M^\Lambda$ is made at most countable, we modify Definition~\ref{def:le-countable-model} as follows:
\begin{definition}\label{def:lt-countable-model}
  We define a non-empty subset $W'\subseteq W^\Lambda$ and an at most countable submodel $M':=M^\Lambda\restriction_{W'}$ of $M^\Lambda$ for $W'$ by induction as follows:
  \begin{enumerate}[(1)]
    \item Let $W_0:=\{\Gamma^+,\Omega^+\}$.
    \item For any $x\in W_m$ and any formula $\Diamond\psi$ such that $M^\Lambda,x\models\Diamond\psi$, we can choose a point $y_{x,\psi}\in W^\Lambda$ such that $xR^\Lambda y_{x,\psi}$ and $M^\Lambda,y_{x,\psi}\models\psi$.
    Then, a set of worlds $W_{m+1}$ is defined as follows: $$W_{m+1}:=W_m\cup\{y_{x,\psi}\mid x\in W_m, \ M^\Lambda,x\models\Diamond\psi\}\cup\{\mathrm{ref}(x)\mid x\in W_m\}.$$
    \item Let $W':=\bigcup_{m=0}^\infty W_m$.
  \end{enumerate}
\end{definition}
\begin{lemma}\label{lem:lt-filter-at-most-countable}
  $$M',\Gamma^+\models\Gamma\iff M^\Lambda,\Gamma^+\models\Gamma$$
\end{lemma}
\begin{proof}
  By Lemma~\ref{lem:selective-truth} and choosing $x=\Gamma^+$, we have $M',\Gamma^+\models\Gamma\iff M^\Lambda,\Gamma^+\models\Gamma$.
\end{proof}
Note that $M'$ has a non-empty final cluster since $\Omega^+\in W'$.
In addition, $M'$ is an at most countable, rooted, transitive model with a non-empty final cluster.
\begin{lemma}\label{lem:lt-restricted-star}
  The submodel $M'$ satisfies $\mathsf{RSP}$ after selective filtration by Definition~\ref{def:lt-countable-model}.
\end{lemma}
\begin{proof}
  For any point $x\in W'$, $\mathrm{ref}(x)\in W'$ holds by Definition~\ref{def:lt-countable-model}, and we have $xR'\mathrm{ref}(x)$ and $\mathrm{ref}(x)R'\mathrm{ref}(x)$.
  Since the canonical model $M^\Lambda$ satisfies $\mathsf{RSP}$ by Proposition~\ref{prop:canonical-star} (i.e. $R^\Lambda(x)=R^\Lambda(\mathrm{ref}(x))$), the following holds:
  $$R'(x)=R^\Lambda(x)\cap W'=R^\Lambda(\mathrm{ref}(x))\cap W'=R'(\mathrm{ref}(x)).$$
  Thus, $M'$ satisfies $\mathsf{RSP}$.
\end{proof}
\begin{proposition}\label{prop:lt-countable-model}
  There exists an at most countable rooted transitive frame $F=(W,R)$ with a non-empty final cluster that satisfies $\mathsf{RSP}$ such that $\Gamma$ is satisfiable at the root of $F$.
\end{proposition}
\begin{proof}
  For a canonical model $M^\Lambda$ of $\Lambda$, we can construct a submodel $M'=(W',R',V')$ by Definition~\ref{def:lt-countable-model}.
  Its frame $F=(W',R')$ is transitive, has root $\Gamma^+$ and final point $\Omega^+$, and satisfies $\mathsf{RSP}$ by Lemma~\ref{lem:lt-restricted-star}.
  By Lemma~\ref{lem:lt-filter-at-most-countable}, $M',\Gamma^+\models\Gamma$ holds.
\end{proof}
\begin{theorem}\label{thm:lt-strong-completeness}
  For every $n\geq2$, $\Lambda=OI.2$ has strong completeness for the frame $F_n=(\mathbb{R}^n,<)$.
\end{theorem}
\begin{proof}
  It suffices to show that $\Gamma\models_{F_n}\varphi$ implies $\Gamma\vdash_{\Lambda}\varphi$ for any set of formulae $\Gamma\cup\{\varphi\}$.
  By Proposition~\ref{prop:completeness-satisfiable}, it suffices to show that $\Gamma$ is satisfiable on $F_n$ whenever $\Gamma$ is a $\Lambda$-consistent set.
  By Corollary~\ref{cor:Fn_to_F2_p-mor} and Lemma~\ref{lem:pull-back}, it suffices to show that $\Gamma$ is satisfiable on $F_2$ whenever $\Gamma$ is a $\Lambda$-consistent set.

  By Proposition~\ref{prop:lt-countable-model}, $\Gamma$ is satisfiable at the root of an at most countable transitive frame $F$ with a non-empty final cluster that satisfies $\mathsf{RSP}$.
  By Lemma~\ref{lem:pull-back} and Proposition~\ref{prop:lt-geometric-realization}, $\Gamma$ is satisfiable at $C^\varepsilon$ on $\mathcal{C}_<$.
  Since $\mathcal{C}_<$ is a cone in $F_2$, $\Gamma$ is satisfiable on $F_2$ by Lemma~\ref{lem:generated-truth}.
\end{proof}

\section{Further results}
We can consider two further variations $\alpha$ and $\beta$ of the relations $\leq$ and $<$, based on whether or not we include the apex and the boundary of a light cone.
The relations $\alpha$ and $\beta$ are defined as follows:
$$x\alpha y\iff x\leq y\ \text{and}\ x\neq y,\quad x\beta y\iff x<y\ \text{or}\ x=y.$$
The axiomatisation of the set of valid formulae on a frame under the relation $\beta$ has already been solved by Goldblatt [\citen{goldblatt1980}].
It is known that $L(\mathbb{R}^n,\beta)=S4.2$ holds for any $n\geq2$.
\subsection{A further strong completeness result}
The strong completeness of $L(\mathbb{R}^n,\beta)$ is proved by the same method as in this paper.
\begin{corollary}\label{cor:beta-strong-completeness}
  For every $n\geq2$, $S4.2$ is strongly complete with respect to $(\mathbb{R}^n,\beta)$.
\end{corollary}
\begin{proof}
  By Proposition~\ref{prop:le-countable-model}, we can take an at most countable, rooted, reflexive, and transitive frame $F=(W,R)$ with a non-empty final cluster on which an $S4.2$-consistent set $\Gamma$ is satisfiable.
  This frame $F$ satisfies $\mathsf{RSP}$ obviously due to reflexivity.
  Thus, there exists a surjective $p$-morphism $f:(\mathcal{C}_<,<)\to F$ due to Proposition~\ref{prop:lt-geometric-realization}.

  Since $f(A\cup B)=f(A)\cup f(B)$ for any sets $A$ and $B$, we have the following equation for any $x\in\mathcal{C}_<$ due to reflexivity of $R$ and Lemma~\ref{lem:p-morphism-image}:
  $$f(\beta(x))=f(<(x)\cup\{x\})=f(<(x))\cup\{f(x)\}=R(f(x))\cup\{f(x)\}=R(f(x)).$$
  By Lemma~\ref{lem:p-morphism-image}, there exists a surjective $p$-morphism $f:(\mathcal{C}_<,\beta)\to F$.

  A cone $\mathcal{C}_\beta:=\mathrm{Cone}_{\beta}(0,-1)=\{x\in\mathbb{R}^2\mid (0,-1)<x\}\cup\{(0,-1)\}=\mathcal{C}_<$ is also a cone with respect to $\beta$.
  A $p$-morphism remains a $p$-morphism after taking the reflexive closures of both its domain and codomain relations.
  Thus, the coordinate projections in Lemma~\ref{lem:appendix-projection} are also surjective $p$-morphisms for $\beta$.

  In the same way as Theorem~\ref{thm:le-strong-completeness}, we can obtain the strong completeness of $S4.2$ with respect to $(\mathbb{R}^n,\beta)$.
\end{proof}
\subsection{Related results on the irreflexive causal relation}
On the other hand, the problem of axiomatizing $L(\mathbb{R}^n,\alpha)$ posed by Goldblatt [\citen{goldblatt1980}] has remained open for many years.
The following partial results have been obtained so far.

Let $\mathcal{A}_n:=L(\mathbb{R}^n,\alpha)$.
It is known that the inclusion sequence $\mathcal{A}_2\supsetneq\mathcal{A}_3\supseteq\mathcal{A}_4\supseteq\cdots$ holds by [\citen{shapirovskyShehtman2005}, Proposition 6.3].
In addition, for any $n\geq2$, the valid formula $a\alpha f\in\mathcal{A}_n$ (after-formula) has been identified in [\citen{shapirovskyShehtman2005}].
Although it is denoted by ``$Aaf$'' in [\citen{shapirovskyShehtman2005}], we use the notation $a\alpha f$ introduced in the paper [\citen{lewisVanDerSchaaf2026}], published in 2026.
The after-formula is defined as follows:
$$a\alpha f:=\Diamond(\Diamond(p_1\land\neg p_2\land\Box\neg p_2)\land\Diamond(p_2\land\neg p_1\land\Box\neg p_1))\land\Diamond q\to\Diamond(\Diamond p_1\land\Diamond q)\lor\Diamond(\Diamond p_2\land\Diamond q).$$
Lewis--van der Schaaf show that $a\alpha f$ is valid on general smooth spacetimes, and introduce the formula $a\alpha_2 f$ (after-2-formula) that is valid on two-dimensional spacetimes in [\citen{lewisVanDerSchaaf2026}].
The after-2-formula is defined as follows:
$$a\alpha_2f:=\Diamond(p_1\land\neg p_2\land\Box\neg p_2)\land\Diamond(p_2\land\neg p_1\land\Box\neg p_1)\land\Diamond q\to\Diamond(\Diamond p_1\land\Diamond q)\lor\Diamond(\Diamond p_2\land\Diamond q).$$

Cutting the causal future cones of a finite family of points in $\mathbb{R}^n$ by a sufficiently late constant-time hyperplane gives closed $(n-1)$-dimensional balls (cf. [\citen{shapirovskyShehtman2005}]).
The relation $\alpha$ corresponds to reverse proper inclusion of these balls.
In two-dimensional spacetime, the balls are closed intervals.
So, it is interesting to note that the logic $\mathcal{A}_2$ is deeply related to the following frame (cf. [\citen{bresolinEtAl2010}]).
\begin{enumerate}[(1)]
  \item Let $I(D):=\{[b,e]\mid b\in D,\ e\in D,\ b\prec e\}$, i.e. a set of closed (non-degenerate) intervals over a dense total order $(D,\prec)$.
  \item Let $\sqsubset$ be a binary relation on $I(D)$ that satisfies $I\sqsubset J\iff I\subsetneq J$ (i.e. proper inclusion) for any intervals $I\in I(D)$ and $J\in I(D)$.
  \item For a triple $M=(I(D),\sqsubset,V)$, a (Kripke) model is defined in the usual way, except for the following definition for any formula $\psi$ and $I\in I(D)$:
  $$M,I\models\Diamond\psi\iff\ \text{there exists an interval}\ J\in I(D)\ \text{such that}\ J\sqsubset I\ \text{and}\ M,J\models\psi.$$
  Hereafter, $L(I(D),\sqsubset)$ denotes the set of valid formulae under this semantics (i.e. $L(I(D),\sqsubset^{-1})$ in the standard Kripke semantics of Section 2 where $\sqsubset^{-1}$ is the converse relation of $\sqsubset$).
\end{enumerate}

The author has also obtained the following related partial results, whose proofs are not included in this paper.
\begin{enumerate}[(1)]
  \item We have $L(\mathbb{R}^2,\alpha)\not\subseteq D4.2+ad+a\alpha_2f$ with the density axiom $ad:=ad_1$.
  \item We have $L(I(\mathbb{R}),\sqsubset)+.2=\mathcal{A}_2$ (i.e. a relative axiomatisation).
\end{enumerate}

Returning to the motivations in Section~1, for $\leq$, $<$, and $\beta$, our theorems show that not only valid formulae but also local consequence from arbitrary premises is independent of the dimension.
In contrast, the dimension-dependence of $\alpha$ reveals that the expressivity of monomodal causal languages depends on whether the light boundary or the apex is included, clarifying the scope of capturing relativistic spacetime structure.

\subsection{The necessity of countability}
The countability assumption in Theorems~\ref{thm:le-strong-completeness} and~\ref{thm:lt-strong-completeness} and Corollary~\ref{cor:beta-strong-completeness} is essential.
The same counterexample also works for $\alpha$.
\begin{proposition}\label{prop:uncountable}
  Suppose that $\mathsf{Prop}$ is uncountable.
  For every $n\geq2$ and $R\in\{\leq,<,\alpha,\beta\}$, $L(\mathbb{R}^n,R)$ is not strongly complete with respect to $(\mathbb{R}^n,R)$.
\end{proposition}
\begin{proof}
  Let $\Lambda:=L(\mathbb{R}^n,R)$.
  By Proposition~\ref{prop:completeness-satisfiable}, it suffices to give a $\Lambda$-consistent set $\Gamma$ which is not satisfiable on $(\mathbb{R}^n,R)$.
  The idea is to require uncountably many pairwise disjoint non-empty open sets in $\mathbb{R}^n$.

  Take pairwise distinct propositional variables $q,s,t$ and $p_i$ $(i\in I)$, where $I$ is uncountable.
  Let
  \begin{align*}
    \chi&:=\Diamond(s\land\neg t\land\Box\neg t)\land\Diamond(t\land\neg s\land\Box\neg s),\\
    \Gamma_1&:=\{\Diamond(\Box p_i\land\neg q\land\Diamond(q\land\chi))\mid i\in I\},\\
    \Gamma_2&:=\{\Box\neg(p_i\land p_j\land\Diamond(s\lor t))\mid i,j\in I,\ i\neq j\},\\
    \Gamma&:=\Gamma_1\cup\Gamma_2.
  \end{align*}
  \begin{minipage}[c]{.35\linewidth}
    
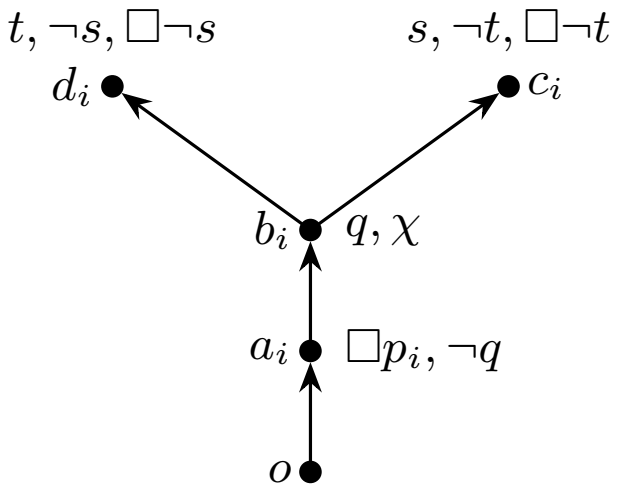
\centering
    \begin{tikzpicture}[font=\small,>=Stealth,
      dot/.style={circle,fill=black,inner sep=1.5pt},
      stepedge/.style={->,semithick,shorten <=1.8pt,shorten >=2.1pt}]
      \coordinate (o) at (0,0);
      \coordinate (a) at (0,.8);
      \coordinate (b) at (0,1.6);
      \coordinate (c) at (1.31,2.55);
      \coordinate (d) at (-1.31,2.55);
      \foreach \u/\v in {o/a,a/b,b/c,b/d} \draw[stepedge] (\u) -- (\v);
      \foreach \u in {o,a,b,c,d} \node[dot] at (\u) {};
      \node[left] at (o) {$o$};
      \node[left] at (a) {$a_i$};
      \node[left] at (b) {$b_i$};
      \node[right=3pt] at (a) {$\Box p_i,\neg q$};
      \node[right=3pt] at (b) {$q,\chi$};
      \node[right] at (c) {$c_i$};
      \node[left] at (d) {$d_i$};
      \node[above=3pt] at (c) {$s,\neg t,\Box\neg t$};
      \node[above=3pt] at (d) {$t,\neg s,\Box\neg s$};
    \end{tikzpicture}
  \end{minipage}\hfill
  \begin{minipage}[c]{.625\linewidth}
    Suppose that $M,o\models\Gamma_1$ for $M=(\mathbb{R}^n,R,V)$.
    For each $i\in I$, we can take points $a_i,b_i$ such that $oRa_iRb_i$ as shown on the left.
    Since $q$ is false at $a_i$ and true at $b_i$, we have $a_i\neq b_i$.
    By $\chi$, there are two successors $c_i,d_i$ of $b_i$.
    They are distinct since $s$ holds at $c_i$ and $\neg s$ holds at $d_i$.
    Also, $c_iRd_i$ is impossible since $\Box\neg t$ holds at $c_i$ and $t$ holds at $d_i$.
    Similarly, $d_iRc_i$ is impossible.
    The role of $\chi$ is to provide two incomparable successors.
    Note that $\chi$ is used in the after-formula in Subsection~5.2.
    This guarantees that at least one of them lies strictly inside the cone of $a_i$.
  \end{minipage}
  \par\smallskip
  On the other hand, $R(a_i)\subseteq V(p_i)$ since $\Box p_i$ holds at $a_i$.
  Since $R(a_i)\cap R(a_j)\neq\emptyset$, we cannot require $V(p_i)\cap V(p_j)=\emptyset$ for $i\neq j$.
  The formulae in $\Gamma_2$ allow this overlap but require that $\Diamond(s\lor t)$ is false at any successor of $o$ where both $p_i$ and $p_j$ hold.

  (1) \textit{$\Gamma$ is $\Lambda$-consistent.}
  Let $\Delta$ be a finite subset of $\Gamma$ and let $J$ be the finite set of indices occurring in $\Delta$.
  We first consider the case of $n=2$ and $J=\{i,j\}$ for the relation $\leq$.
  As shown in Figure~\ref{fig:uncountable-valuation}, put $a_i=(-4,0)$ and $a_j=(4,0)$.
  Put $b_i=(-4,1)$, $c_i=(-3,3)$ and $d_i=(-5,3)$ and arrange $b_j,c_j,d_j$ in the same way above $a_j$.
  Let $V(q):=\{b_i,b_j\}$, $V(s):=\{c_i,c_j\}$ and $V(t):=\{d_i,d_j\}$.
  Let $p_i$ and $p_j$ hold exactly on $R(a_i)$ and $R(a_j)$, respectively.
  The two futures first meet at $(0,4)$.
  From their intersection, we cannot go back to time $3$ to reach any of $c_i,d_i,c_j,d_j$.
  \begin{figure}[H]
    \centering
    \begin{tikzpicture}[x=.665cm,y=.665cm,>=Stealth,font=\small,
      dot/.style={circle,fill=black,inner sep=1.65pt},
      paperlabel/.style={fill=white,inner sep=1.4pt},
      future/.style={semithick,->,shorten <=2pt,shorten >=2pt},
      gridline/.style={thin,dashed,black!60}]
      \draw[->,thin] (-10.25,-5.65) -- (-10.25,6.48) node[above] {time};
      \draw[->,thin] (-10.55,0) -- (10.2,0) node[right] {space};
      \foreach \yy/\tt in {-5/-5,0/0,1/1,3/3,4/4}{
        \draw[thin] (-10.41,\yy) -- (-10.1,\yy);
        \node[left=2pt] at (-10.41,\yy) {$\tt$};
      }
      \draw[gridline] (-10.25,1) -- (5.3,1);
      \draw[gridline] (-10.25,3) -- (7.75,3);
      \draw[gridline] (-10.25,4) -- (0,4);
      \draw[gridline] (-10.25,-5) -- (0,-5);
      \path[pattern=north east lines,pattern color=black!55]
        (0,4) -- (1.95,5.95) -- (-1.95,5.95) -- cycle;
      \node[above] at (0,5.98) {$V(p_i)\cap V(p_j)$};
      \node[dot,label={[below=1pt]$o_5=(0,-5)$}] (origin) at (0,-5) {};
      \draw[<->,thin] (-3.9,-1.32) -- (3.9,-1.32)
        node[midway,paperlabel] {$8>6$};
      \foreach \x/\k/\side in {-4/i/left,4/j/right}{
        \draw[semithick] ({\x-5.95},5.95) -- (\x,0) -- ({\x+5.95},5.95);
        \draw[black!65,thin] (\x,-.17) -- (\x,-1.56);
        \coordinate (a\k) at (\x,0);
        \coordinate (b\k) at (\x,1);
        \coordinate (c\k) at ({\x+1},3);
        \coordinate (d\k) at ({\x-1},3);
        \draw[future,dashed] (origin.center) -- (a\k);
        \draw[future] (a\k) -- (b\k);
        \draw[future] (b\k) -- (c\k);
        \draw[future] (b\k) -- (d\k);
        \foreach \pt in {a,b,c,d} \node[dot] at (\pt\k) {};
        \node[below \side=3pt,inner sep=.5pt] at (a\k) {$a_\k=(\x,0)$};
        \node[left=2pt,paperlabel,inner sep=.65pt] at (b\k) {$b_\k$};
        \node[right=2pt,paperlabel,inner sep=.65pt,yshift=1.3pt] at (b\k) {$(q)$};
        \node[above=3pt,paperlabel] at (c\k) {$c_\k\ (s)$};
        \node[above=3pt,paperlabel] at (d\k) {$d_\k\ (t)$};
        \node[paperlabel] at ({1.29*\x},5.07) {$V(p_\k)=R(a_\k)$};
      }
    \end{tikzpicture}
    \caption{An example of a valuation $V$ on $(\mathbb{R}^2,\leq)$ for $J=\{i,j\}$. The hatched region starts at time $4$, while all points satisfying $s$ or $t$ lie at time $3$.}
    \label{fig:uncountable-valuation}
  \end{figure}
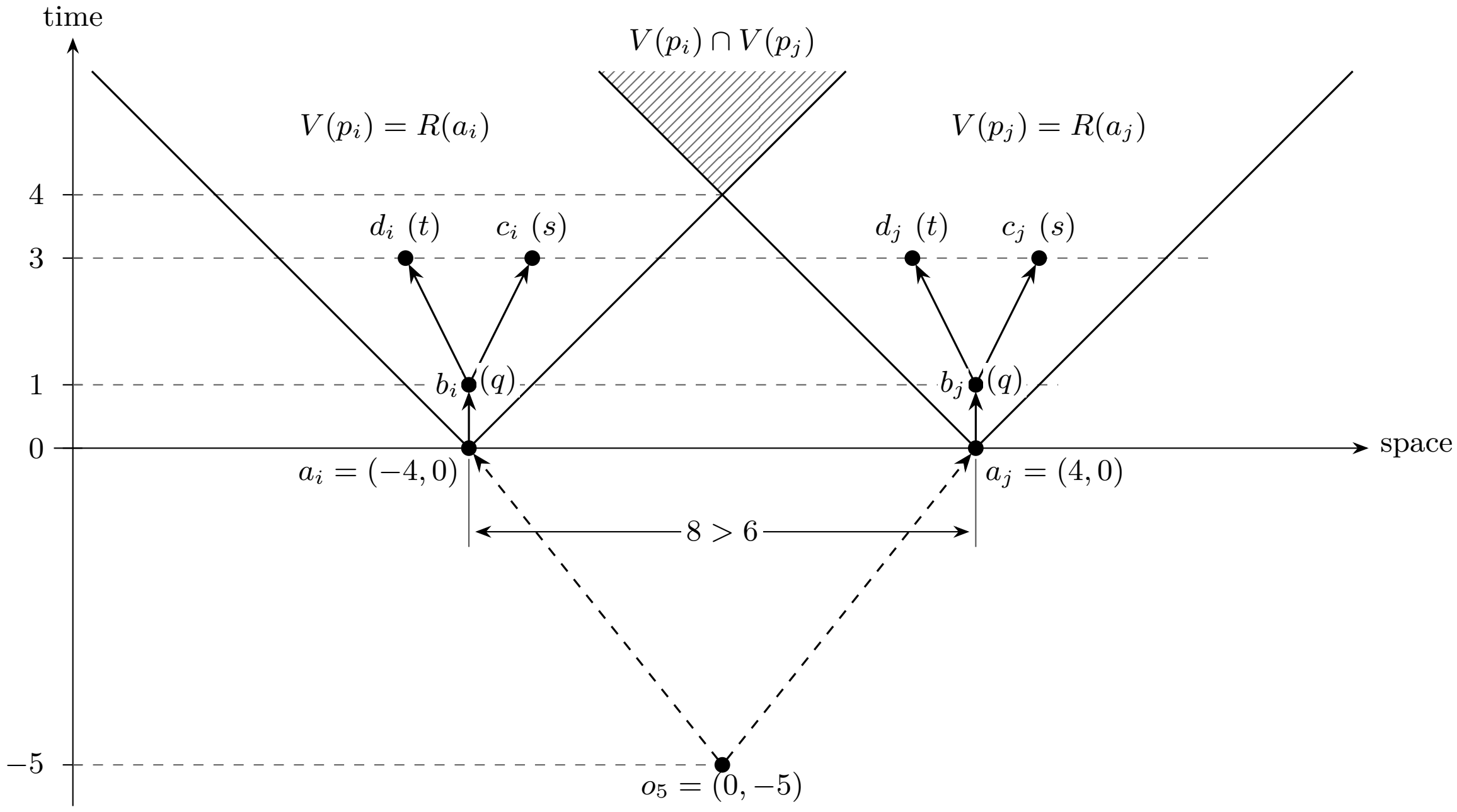
  In general, take points $u_i\in\mathbb{R}^{n-1}$ $(i\in J)$ at pairwise distances greater than $6$.
  Fix a unit vector $e\in\mathbb{R}^{n-1}$ and put $a_i:=(u_i,0),\quad b_i:=(u_i,1),\quad c_i:=(u_i+e,3),\quad d_i:=(u_i-e,3)$.
  
  Define a valuation $V$ by
  $$V(p_i):=R(a_i)\ (i\in J),\quad V(q):=\{b_i\mid i\in J\},\quad V(s):=\{c_i\mid i\in J\},\quad V(t):=\{d_i\mid i\in J\},$$
  and let $M:=(\mathbb{R}^n,R,V)$, where the remaining variables are false everywhere.
  Put $o_T:=(0,\ldots,0,-T)$.
  Since $J$ is finite, we can take $T>\|u_i\|$ for every $i\in J$.
  Then $o_T<a_i$ and hence $o_TRa_i$ for every $i\in J$.

  For each $i\in J$, we have $a_i<b_i$, $b_i<c_i$ and $b_i<d_i$.
  All the $c_i$ and $d_i$ are distinct and have the same time coordinate.
  Hence, no $c_i$ can access any $d_j$, and conversely.
  Thus, $M,b_i\models q\land\chi$ and $M,a_i\models\Box p_i\land\neg q$.
  Since $o_TRa_i$ and $a_iRb_i$ for all $i\in J$, we obtain $M,o_T\models\Delta\cap\Gamma_1$.

  To check $\Delta\cap\Gamma_2$, let $x=(u,\tau)$ satisfy both $p_i$ and $p_j$ for distinct $i,j\in J$.
  Since $x\in V(p_i)\cap V(p_j)=R(a_i)\cap R(a_j)$, both $\|u_i-u\|$ and $\|u_j-u\|$ are at most $\tau$.
  Thus,
  $$6<\|u_i-u_j\|=\|u_i-u+u-u_j\|\leq\|u_i-u\|+\|u-u_j\|\leq 2\tau.$$
  It follows that $\tau>3$, so $M,x\not\models\Diamond(s\lor t)$ as in Figure~\ref{fig:uncountable-valuation}.
  Hence, $M,o_T\models\Delta\cap\Gamma_2$.
  We have $M,o_T\models\Delta$.
  Since $M,o_T\models\bigwedge\Delta$, we obtain $\bigwedge\Delta\to\bot\notin\Lambda$.
  Since $\Delta$ was arbitrary, $\Gamma$ is $\Lambda$-consistent.
  
  (2) \textit{$\Gamma$ is not satisfiable on $(\mathbb{R}^n,R)$.}
  Suppose that $M,o\models\Gamma$ for some model $M$ on $(\mathbb{R}^n,R)$ and point $o$.
  For each $i\in I$, take $a_i,b_i,c_i,d_i$ as in the diagram for $\Gamma_1$.
  Here, we no longer assume the particular positions of these points in (1).

  First, we show that $a_i<e_i$ for some $e_i\in\{c_i,d_i\}$.
  For $<$ and $\beta$, we have $a_i<b_i$ since $a_iRb_i$ and $a_i\neq b_i$, so we can take $e_i:=c_i$.
  For $\leq$ and $\alpha$, both points belong to the causal future of $a_i$.
  Suppose that both points $c_i$ and $d_i$ lie on the light boundary of $a_i$.
  Since $a_i\leq b_i\leq c_i$, the equality case of the triangle inequality implies that $b_i$ lies on the light segment from $a_i$ to $c_i$.
  The same holds for $d_i$ in place of $c_i$.
  Since $a_i\neq b_i$, there is only one light ray through $a_i$ and $b_i$ (Figure~\ref{fig:uncountable-open}(a)).
  Thus, the distinct points $c_i$ and $d_i$ on this ray satisfy $c_iRd_i$ or $d_iRc_i$ even for $\alpha$ since $c_i\neq d_i$.
  This is a contradiction.
  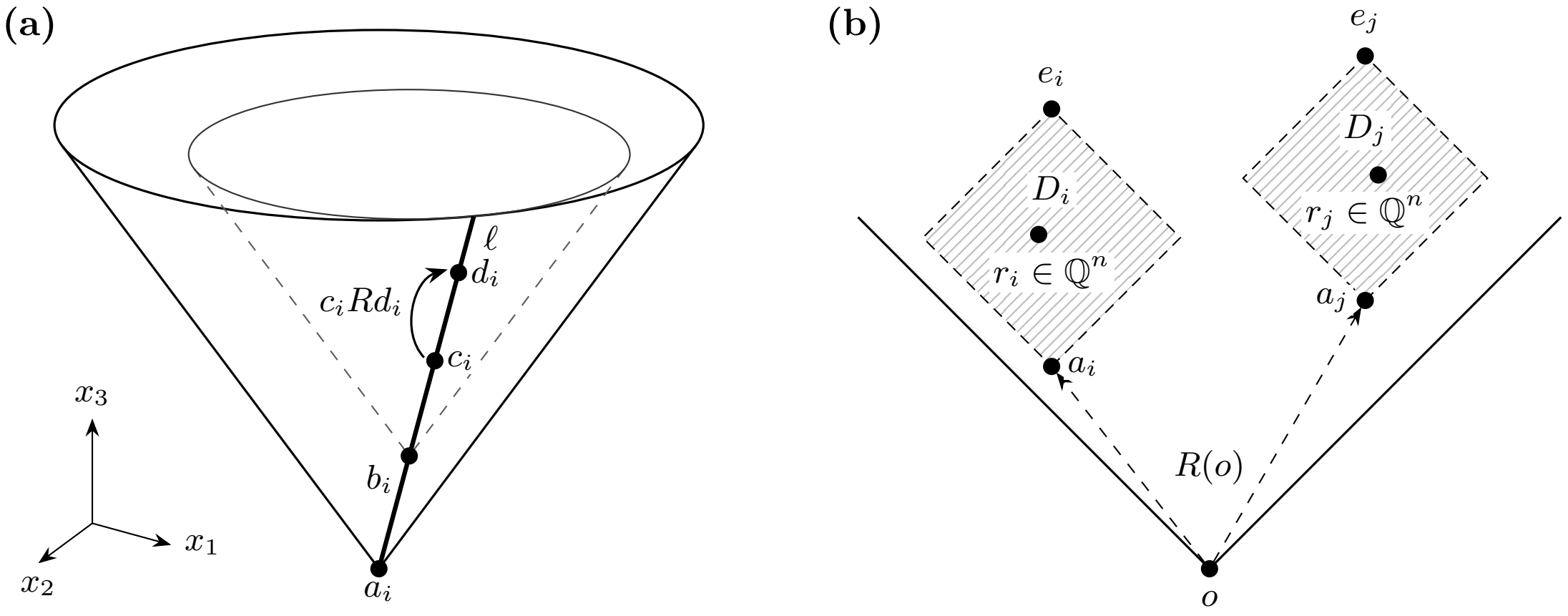
\begin{figure}[H]
    \centering
    \begin{tikzpicture}[font=\small,>=Stealth,
      dot/.style={circle,fill=black,inner sep=1.6pt},
      paperlabel/.style={fill=white,inner sep=1pt},
      guide/.style={thin,dashed,black!64}]
      \begin{scope}
        \node[font=\bfseries] at (-3.23,5.02) {(a)};
        \coordinate (a) at (0,0);
        \coordinate (top) at (0,4.1);
        \coordinate (g) at ({3*cos(-73)},{4.1+.88*sin(-73)});
        \coordinate (b) at ($(a)!.32!(g)$);
        \coordinate (c) at ($(a)!.59!(g)$);
        \coordinate (d) at ($(a)!.84!(g)$);
        \pgfmathsetmacro{\tang}{asin(-.88/4.1)}
        \coordinate (left) at ({-3*cos(\tang)},{4.1+.88*sin(\tang)});
        \coordinate (right) at ({3*cos(\tang)},{4.1+.88*sin(\tang)});
        \draw[semithick] (left) -- (a) -- (right);
        \draw[semithick] (top) ellipse [x radius=3cm,y radius=.88cm];
        \coordinate (inner) at ($(top)!.32!(g)$);
        \draw[guide] ($(left)!.32!(g)$) -- (b) -- ($(right)!.32!(g)$);
        \draw[black!80,thin] (inner) ellipse [x radius=2.04cm,y radius=.5984cm];
        \draw[very thick] (a) -- (g);
        \foreach \pt in {a,b,c,d} \node[dot] at (\pt) {};
        \node[below] at (a) {$a_i$};
        \node[below left=1.2pt and 3pt,inner sep=1pt] at (b) {$b_i$};
        \node[right=2pt,paperlabel] at (c) {$c_i$};
        \node[right=2pt,paperlabel] at (d) {$d_i$};
        \node[below right=2pt,paperlabel] at (g) {$\ell$};
        \draw[->,semithick] ($(c)+(-.1,.03)$) to[bend left=58]
          node[pos=.56,left=2pt,paperlabel] {$c_i R d_i$} ($(d)+(-.1,.03)$);
        \draw[->,thin] (-2.65,.42) -- (-2.65,1.39) node[above] {$x_3$};
        \draw[->,thin] (-2.65,.42) -- (-1.92,.22) node[right] {$x_1$};
        \draw[->,thin] (-2.65,.42) -- (-3.15,.05) node[below] {$x_2$};
      \end{scope}
      \begin{scope}[xshift=7.68cm]
        \node[font=\bfseries] at (-3.28,5.02) {(b)};
        \coordinate (o) at (0,0);
        \draw[semithick] (-3.25,3.25) -- (o) -- (3.25,3.25);
        \node[dot,label=below:$o$] at (o) {};
        \node at (0,.94) {$R(o)$};
        \foreach \x/\y/\k/\h/\dx in {-1.46/1.87/i/1.19/-.12,1.44/2.48/j/1.13/.12}{
          \begin{scope}[shift={(\x,\y)}]
            \draw[->,dashed,shorten <=2pt,shorten >=2pt] (o) -- (0,0);
            \path[draw=black,densely dashed,pattern=north east lines,pattern color=black!25]
              (0,0) -- (\h,\h) -- (0,{2*\h}) -- (-\h,\h) -- cycle;
            \node[dot,label=above:$e_\k$] at (0,{2*\h}) {};
            \node[dot] at (0,0) {};
            \node[paperlabel] at (0,{\h+.44}) {$D_\k$};
            \node[dot] at (\dx,{\h+.03}) {};
            \node[paperlabel] at (0,{\h-.32}) {$r_\k\in\mathbb{Q}^n$};
          \end{scope}
        }
        \node[right=3pt,paperlabel] at (-1.46,1.87) {$a_i$};
        \node[left=3pt,paperlabel] at (1.44,2.48) {$a_j$};
      \end{scope}
    \end{tikzpicture}
    \caption{(a) The light cones with apices $a_i$ and $b_i$ in three-dimensional spacetime.
    Their boundaries meet along the light ray $\ell$ from $b_i$ onwards.
    The order shown would give $c_iRd_i$.
    This contradicts their incomparability.
    (b) Two disjoint open diamonds $D_i,D_j$ in two-dimensional spacetime, each containing a point with rational coordinates.}
    \label{fig:uncountable-open}
  \end{figure}
  Now, let $D_i:=\{x\in\mathbb{R}^n\mid a_i<x<e_i\}$ be an \emph{open diamond} for each $i\in I$.
  Since $a_i<e_i$, $D_i$ is a non-empty open set in the Euclidean topology by the strict inequalities in Definition~\ref{def:Minkowski-relations}.
  For any $x\in D_i$, we have $oRa_iRxRe_i$ and hence $oRx$.
  Since $M,a_i\models\Box p_i$ and $M,e_i\models s\lor t$, we have $M,x\models p_i\land\Diamond(s\lor t)$.
  If $x\in D_i\cap D_j$ for some $i\neq j$, then $M,x\models p_i\land p_j\land\Diamond(s\lor t)$, contradicting $M,o\models\Gamma_2$.

  Thus, the $D_i$ are pairwise disjoint.
  Since $\mathbb{Q}^n$ is dense in $\mathbb{R}^n$, we can take a point $r_i\in D_i\cap\mathbb{Q}^n$ for each $i\in I$ (Figure~\ref{fig:uncountable-open}(b)).
  Then $r_i\neq r_j$ whenever $i\neq j$, so $i\mapsto r_i$ is an injection from the uncountable set $I$ into $\mathbb{Q}^n$.
  This contradicts the countability of $\mathbb{Q}^n$.
  Hence, $\Gamma$ is not satisfiable on $(\mathbb{R}^n,R)$.
\end{proof}

\section{Future work}
\begin{conjecture}
  For any integer $n\geq3$, $\mathcal{A}_n=\mathcal{A}_{n+1}$ holds.
\end{conjecture}
The reason for this conjecture is that the dimension-distinguishing formulae discussed above in the frame $(\mathbb{R}^n,\alpha)$ distinguish between cases where a light boundary in a light cone consists of either two or infinitely many rays (cf. [\citen{goldblatt1980}, Figure 13] and [\citen{lewisVanDerSchaaf2026}, Lemma 5.3]).
\begin{conjecture}
  For any integer $n\geq3$, $L(\mathbb{R}^n,\alpha)\not\subseteq D4.2+ad+a\alpha f$ holds.
\end{conjecture}
The author expects that this can be proved by successfully extending the proof method for $L(\mathbb{R}^2,\alpha)\not\subseteq D4.2+ad+a\alpha_2f$.
The open questions are shown as follows:
\begin{enumerate}[(1)]
  \item For a countably infinite set $\mathsf{Prop}$, is $\mathcal{A}_n$ strongly complete with respect to $(\mathbb{R}^n,\alpha)$ for every $n\geq2$?
  \item What is an axiomatisation of $\mathcal{A}_n$ and $L(I(D),\sqsubset)$ for every $n\geq2$?
  \item Does $\mathcal{A}_n$ have the finite model property for every $n\geq2$?
  \item Is the equation $L(I(D),\sqsubset)+.2=\mathcal{A}_2$ true for any dense total order $(D,\prec)$?
\end{enumerate}
Another natural future research question is whether the proof methods for Theorem~\ref{thm:le-strong-completeness} and Theorem~\ref{thm:lt-strong-completeness} can be extended or applied to bimodal temporal logics or a temporal logic in general spacetime.

\section*{Acknowledgements}
\phantomsection
\addcontentsline{toc}{section}{Acknowledgements}
I am grateful to Ryo Kashima for advising on my research and suggesting the assignment in Definition~\ref{def:le-geometric-map} and Definition~\ref{def:lt-geometric-map}, which helped unify my original proof based on [\citen{goldblatt1980}] with the proof of Theorem~\ref{thm:lt-strong-completeness}.

I also thank Leonardo Pacheco for suggesting that Goldblatt's construction can be extended from finite to at most countable target frames in order to prove Theorem~\ref{thm:le-strong-completeness}.

I used GPT-6/.../6.3 Astra and Gemini-4 Argon/Neon for literature searches and reading, English writing, and TikZ figures.
The approach to the proofs and its details were developed through collaboration and discussion with them.
I take full responsibility for the content and any remaining errors.

\renewcommand{\refname}{References}

\end{document}